\documentclass[reqno]{amsart}

\usepackage{a4wide}
\usepackage{color}
\usepackage{mathrsfs}
\usepackage{mathtools}
\usepackage{tikz-cd}
\usepackage{amsmath}
\usepackage{amssymb}
\usepackage{bbm}
\numberwithin{equation}{section}
\usepackage[colorlinks,citecolor=green,linkcolor=red]{hyperref}
\usepackage{hyphenat}
\usepackage{lmodern}
\usepackage{esint}

\usepackage[latin1]{inputenc}

\newcommand{\N}{\mathbb{N}}
\newcommand{\R}{\mathbb{R}}
\newcommand{\sfd}{{\sf d}}
\renewcommand{\d}{{\mathrm d}}

\newcommand{\restr}[1]{\lower3pt\hbox{\(|_{#1}\)}}

\newcommand{\nchi}{{\raise.3ex\hbox{\(\chi\)}}}

\newcommand{\1}{\mathbbm 1}
\newcommand{\fr}{\penalty-20\null\hfill\(\blacksquare\)}
\newcommand{\X}{{\rm X}}

\newcommand{\mm}{\mathfrak m}

\newcommand{\LIP}{{\rm LIP}}

\newcommand{\lip}{{\rm lip}}

\newtheorem{theorem}{Theorem}[section]
\newtheorem{corollary}[theorem]{Corollary}
\newtheorem{lemma}[theorem]{Lemma}
\newtheorem{proposition}[theorem]{Proposition}
\newtheorem{definition}[theorem]{Definition}

\newtheorem{remark}[theorem]{Remark}

\title[Equivalent conditions for the double of a non-collapsed \({\sf RCD}\) space]{Equivalent conditions for the double of a \\ non-collapsed \({\sf RCD}\) space along its boundary}

\author{Enrico Pasqualetto}
\address{Department of Mathematics and Statistics,
P.O.\ Box 35, FI-40014 University of Jyvaskyla}
\email{enrico.e.pasqualetto@jyu.fi}

\author{Yu Peng}
\address{Department of Mathematics and Statistics,
P.O.\ Box 35, FI-40014 University of Jyvaskyla}
\email{yu.y.peng@jyu.fi}

\author[Ivan Yuri Violo]{Ivan Yuri Violo}
\address{La Sapienza Universit\`a di Roma, Dipartimento di Matematica Guido Castelnuovo, Piazzale Aldo Moro, 5, 00185 Roma RM, Italy}
\email{{ivanyuri.violo@uniroma1.it}}

\begin{document}
\date{\today} 
\begin{abstract}
The double of a non-collapsed ${\sf RCD}$ space is obtained by gluing two copies of it along their boundary.
Motivated by the Doubling Conjecture, which predicts that this construction preserves the non-collapsed ${\sf RCD}$ condition,
we derive several equivalences and implications relating geometric and analytic properties of the double to conditions
on the original space.

The conditions we consider include, among others, Laplacian bounds for the distance to the boundary and Jacobian comparison
inequalities for the associated needle decomposition. Our main result establishes the equivalence of the following three properties:
the double supports a $1$-Poincar\'{e} inequality, the original space satisfies a lower boundary density estimate, and the original space
supports a boundary Dirichlet $1$-Poincar\'{e} inequality.

As an auxiliary result of independent interest, we prove that every closed, geodesically convex subset of a non-collapsed ${\sf RCD}$
space has locally finite perimeter.
\end{abstract}
\maketitle
\tableofcontents
\section{Introduction}
\subsection{General overview}
Doubling constructions, and more generally gluing constructions, have a long history in the study of lower curvature bounds.
In the setting of Alexandrov geometry, Perelman showed in \cite{Per91} that the double of an Alexandrov space with curvature
bounded from below retains the same lower curvature bound. This result was subsequently extended by Petrunin, who proved in
\cite{Petrunin97} that gluing two Alexandrov spaces along isometric components of their boundaries preserves lower curvature bounds.
These results naturally raise the question of whether analogous statements hold for synthetic lower Ricci curvature bounds.
\medskip

A first answer in this direction was provided by Kapovitch, Ketterer and Sturm \cite{KapovitchKettererSturm23}, who established
the stability of the Riemannian curvature-dimension condition \({\sf RCD}(K,N)\) under gluing constructions in the class of
Alexandrov spaces. Moreover, they formulated a conjecture asserting that the same gluing property holds for non-collapsed
\({\sf RCD}(K,N)\) spaces \cite[Conjecture 1.6]{KapovitchKettererSturm23}. The validity of this conjecture remains open in the
general non-collapsed setting. In particular, the doubling construction, which corresponds to gluing two copies of the same space
along their boundary, is not known to preserve the \({\sf RCD}(K,N)\) condition in full generality. The relevance of this question
in the study of nonsmooth spaces with boundary is also highlighted by Bru\'{e}, Mondino and Semola \cite[Section 6]{BrueMondinoSemola23},
who discuss the doubling assumption in their analysis of the metric measure boundary. In a related direction, Profeta and Sturm proved
in \cite{ProfetaSturm20} that the double of a smooth bounded convex domain in a Riemannian \(n\)-manifold with Ricci curvature bounded
below satisfies the corresponding \({\sf RCD}^*(K,n)\) condition. Several open questions concerning the preservation of lower Ricci
curvature bounds under doubling and gluing constructions are discussed by Ketterer in his survey \cite{Ketterer24}. In particular,
combining results of Bru\'{e}--Naber--Semola \cite{BrueNaberSemola20} and Kapovitch--Ketterer--Sturm \cite{KapovitchKettererSturm23},
Ketterer established that the double of a non-collapsed Gromov--Hausdorff limit of Riemannian manifolds with Ricci curvature bounded below
and convex boundary satisfies the corresponding \({\sf RCD}(K,n)\) condition \cite[Theorem 5.3]{Ketterer24}. In a subsequent work
\cite{Ketterer26}, Ketterer established sharp gluing criteria for weighted Riemannian manifolds.
\medskip

The purpose of the present work is to investigate the interplay between the geometry and analysis of a non-collapsed \({\sf RCD}(K,N)\) space
\(\X\) with boundary and those of its double \(\hat\X\). Although we do not establish the aforementioned doubling conjecture, we obtain several
results characterising various properties of \(\hat\X\) in terms of corresponding conditions on \(\X\), establishing both
equivalences and implications among them. These results provide new insights into the structure of the double and the role played by the
boundary in the synthetic theory of lower Ricci curvature bounds.
\subsection{Statement of results}
For the remainder of the introduction, we fix a \({\sf ncRCD}(K,n)\) space \((\X,\sfd,\mathcal H^n)\), for some \(K\in\R\) and \(n\in\N\)
with \(n\geq 2\). We denote by \(\partial\X\) the boundary of \(\X\) in the sense of De Philippis and Gigli \cite{DePhilippisGigli2018},
and by \((\hat\X,\hat\sfd,\mathcal H^n)\) the metric measure double of \((\X,\sfd,\mathcal H^n)\) along \(\partial\X\). See Section \ref{s:RCD}
for a review of these notions and relevant bibliographical references. The Doubling Conjecture states that \((\hat\X,\hat\sfd,\mathcal H^n)\)
is a \({\sf ncRCD}(K,n)\) space. Our objective is to investigate various necessary conditions for \(\hat\X\) to be \({\sf ncRCD}(K,n)\), and
their mutual relations. Specifically:
\begin{itemize}
\item If \((\hat\X,\hat\sfd,\mathcal H^n)\) is a \({\sf ncRCD}(K,n)\) space, then the (absolutely continuous part of the) measure-valued Laplacian of the distance function
\(\sfd_{\partial\X}\colon\X\to[0,+\infty)\) to the boundary \(\partial\X\) satisfies suitable upper bounds in the interior
\(\X^\circ\coloneqq\X\setminus\partial\X\) of \(\X\).  We observe that these Laplacian bounds are equivalent to other two conditions:
a boundary Jacobian comparison inequality for the needle decomposition induced by \(\nabla\sfd_{\partial\X}\), and the requirement that
the needle decomposition induced by the signed distance function \(\hat\sfd^\sigma_{\partial\X}\colon\hat\X\to\R\) to \(\partial\X\)
consists of \({\sf CD}\) densities. We also show that the dimension-independent versions of these equivalences are
self-improving, in the sense that they imply their sharp counterparts.
\item A weaker necessary condition is a uniform positive lower bound on the \((n-1)\)-dimensional density of the boundary \(\partial\X\), whose validity was conjectured in \cite{BrueNaberSemola20}.
We prove that this property is equivalent to the double space \(\hat\X\) being a \(1\)-PI space (in the sense that it satisfies
suitable doubling and \(1\)-Poincar\'{e} inequalities), as well as to the validity of a boundary Dirichlet \(1\)-Poincar\'{e} inequality
on \(\X\).
\end{itemize}
To state our results more rigorously, we introduce some terminology and notation. We denote by \(\Delta^{\rm ac}\sfd_{\partial\X}\)
the absolutely continuous part (with respect to \(\mathcal H^n\)) of the measure-valued Laplacian of \(\sfd_{\partial\X}\), in the sense
of Cavalletti and Mondino \cite{Ca:Mo:20}. We denote by \(\{h_\alpha^{\partial\X}\}_{\alpha\in Q}\) the one-dimensional densities associated
with the needle decomposition induced by the gradient of \(\sfd_{\partial\X}\) through the localisation procedure;
see e.g.\ \cite{CavallettiMilman,Ca:Mo:20}. The domain \(I_\alpha^{\partial\X}\) of \(h_\alpha^{\partial\X}\) can be chosen
to be a closed interval with \(\sup(I_\alpha^{\partial\X})=0\). Accordingly, we denote by
\(\hat h^{\partial\X}_\alpha\colon I_\alpha^{\partial\X}\cup(-I_\alpha^{\partial\X})\to[0,+\infty)\)
the even reflection of \(h_\alpha^{\partial\X}\), as defined in \eqref{eq:def_even_reflection}. We denote by \(\tan_\kappa\) the
generalised tangent functions defined in \eqref{eq:def_gener_tan_fc}. Finally, we consider the following conditions on \(\hat\X\) and \(\X\):
\begin{itemize}
\item We say that \(\hat\X=(\hat\X,\hat\sfd,\mathcal H^n)\) is a \emph{\(1\)-PI space} if it is semilocally doubling and supports
a semilocal \(1\)-Poincar\'{e} inequality, in the sense of Definition \ref{def:PI}.
\item We say that \(\X=(\X,\sfd,\mathcal H^n)\) supports a \emph{boundary Dirichlet \(1\)-Poincar\'{e} inequality} (abbreviated
to \emph{BDPI}) if it satisfies a semilocal version of an inequality of the form
\[
\int_{B_\X(x,r)}|f|\,\d\mathcal H^n\leq C_{BDP}\,r\int_{B_\X(x,\lambda r)}\lip(f)\,\d\mm
\]
for \(x\in\partial\X\), \(r>0\) and \(f\in\LIP_c(\X^\circ)\). See Definition \ref{def:BDPI} for the precise formulation.
\item We say that \(\X=(\X,\sfd,\mathcal H^n)\) satisfies a \emph{lower boundary density estimate} (abbreviated to \emph{LBDE})
if a semilocal version of the following inequality holds:
\[
\mathcal H^{n-1}(\partial\X\cap B_\X(x,r))\geq c_B\,r^{n-1}
\]
for \(x\in\partial\X\) and \(r>0\). See Definition \ref{def:LBDE} for the precise formulation.
\end{itemize}
We can therefore summarise the implications and equivalences between the various conditions established or observed
in this work in the following diagram.
{\small
\[\begin{tikzcd}
& \boxed{\hat\X\text{ is }{\sf ncRCD}(K,n)} \arrow[d,Rightarrow] & \\
\boxed{\frac{\d}{\d t}\log h^{\partial\X}_\alpha(t)\geq-(n-1)\tan_{\frac{K}{n-1}}(t)}
\arrow[r,Leftrightarrow,shorten >=5pt,shorten <=5pt] &
\boxed{\begin{gathered}\Delta^{\rm ac}\sfd_{\partial\X}\leq-(n-1)\tan_{\frac{K}{n-1}}\circ\sfd_{\partial\X}
\\ \text{in the interior }\X^\circ\end{gathered}}
\arrow[r,Leftrightarrow,shorten >=5pt,shorten <=5pt] \arrow[d,Leftrightarrow] &
\boxed{\begin{gathered}\hat h^{\partial\X}_\alpha\text{ are }{\sf CD}(K,n) \\ \text{densities}\end{gathered}} \\
\boxed{\frac{\d}{\d t}\log h^{\partial\X}_\alpha(t)\geq-Kt}
\arrow[r,Leftrightarrow,shorten >=5pt,shorten <=5pt] &
\boxed{\begin{gathered}\Delta^{\rm ac}\sfd_{\partial\X}\leq-K\sfd_{\partial\X}
\\ \text{in the interior }\X^\circ\end{gathered}}
\arrow[r,Leftrightarrow,shorten >=5pt,shorten <=5pt] \arrow[d,Rightarrow] &
\boxed{\begin{gathered}\hat h^{\partial\X}_\alpha\text{ are }{\sf CD}(K,\infty) \\ \text{densities}\end{gathered}} \\
\boxed{\X\text{ supports a BDPI}}
\arrow[r,Leftrightarrow,shorten >=5pt,shorten <=5pt] & \boxed{\hat\X\text{ is a }1\text{-PI space}}
\arrow[r,Leftrightarrow,shorten >=5pt,shorten <=5pt] & \boxed{\X\text{ satisfies a LBDE}}
\end{tikzcd}\]
}

We point out that the validity of the (adimensional) Laplacian bound \(\Delta^{\rm ac}\sfd_{\partial\X}\leq-K\sfd_{\partial\X}\)
in \(\X^\circ\) is precisely the content of \cite[Open Question 7.3]{BrueNaberSemola20}.
\medskip

The equivalence between the Laplacian bound for \(\sfd_{\partial\X}\), the Jacobian comparison for the needle decomposition
induced by \(\nabla\sfd_{\partial\X}\), and the validity of the \({\sf CD}\) condition for the corresponding even reflections
is addressed in Theorem \ref{thm:equiv_sharp_Lapl_bound}. The equivalence between the conditions that \(\hat\X\) is a \(1\)-PI space,
that \(\X\) satisfies a LBDE and that \(\X\) supports a BDPI is established by Theorems \ref{thm:PI_to_bdry_est}, \ref{thm:dirichlet}
and \ref{thm:BDP_to_PI}. The vertical implications in the above diagram are discussed in Theorem \ref{thm:vertical_implications}.
They follow from the aforementioned equivalence results together with Corollary \ref{cor:self-improv_needles} and
Proposition \ref{prop:needles_to_BDP_cl1}.
\medskip

Along the way, we obtain a result of independent interest: every closed, geodesically convex subset of a \({\sf ncRCD}(K,n)\) space
has locally finite perimeter. We prove this result in Section \ref{s:convex_are_FP}, by combining the results of \cite{BrueNaberSemola20}
with the metric version of Federer's criterion established by Lahti in \cite{lahti2020federer}. This result plays a role in the proof of Theorem
\ref{thm:PI_to_bdry_est}. It also provides a positive answer to a question posed to the first-named author by Marco Pozzetta a few years ago.
\subsection*{Acknowledgments}
E.\ Pasqualetto and Y.\ Peng were supported by the Research Council of Finland grant 362898. I.\ Y.\ Violo is a member of INDAM-GNAMPA
and acknowledges the support by the European Union (ERC ConFine, 101078057).
The authors would like to thank Elia Bru\`{e} for helpful discussions related to this work, especially for bringing the boundary
Dirichlet 1-Poincar\'{e} inequality to their attention.
\section{Preliminaries}
Throughout this paper, to indicate that a constant or function \(C\) depends only on given quantities
\(a_1,a_2,\ldots\), we write \(C=C[a_1,a_2,\ldots]\). With \(\mathscr L^1\), we denote the Lebesgue measure in \(\R\).
\subsection{Metric measure spaces}
In this paper, by a \emph{metric measure space} \((\X,\sfd,\mm)\) we mean a complete separable metric space \((\X,\sfd)\)
together with a Borel measure \(\mm\geq 0\) on \(\X\) that is finite on balls. We denote by \(\LIP(\X)\) the set of all
Lipschitz functions \(f\colon\X\to\R\). Given an open set \(\Omega\subseteq\X\), we denote by \(\LIP_c(\Omega)\) the set
of all Lipschitz functions \(f\colon\Omega\to\R\) whose support \({\rm spt}(f)\subseteq\Omega\) is compact, and thus
\(\sfd({\rm spt}(f),\partial\Omega)>0\). The set of all locally Lipschitz functions \(f\colon\Omega\to\R\) will be denoted by
\(\LIP_{loc}(\Omega)\). To any given function \(f\in\LIP_{loc}(\Omega)\) we associate its \emph{local Lipschitz constant}
\(\lip(f)\colon\Omega\to[0,+\infty)\), which is defined as
\[
\lip(f)(x)\coloneqq\limsup_{y\to x}\frac{|f(y)-f(x)|}{\sfd(y,x)}\quad\text{ for every }x\in\Omega,
\]
with the convention that \(\lip(f)(x)\coloneqq 0\) when \(x\) is an isolated point of \(\X\). Given any \(x\in\X\) and
\(r>0\), we denote by \(B_\X(x,r)\coloneqq\{y\in\X:\sfd(x,y)<r\}\) the open ball of center \(x\) and radius \(r\). For any
\(k\in[0,\infty)\), the \(k\)-dimensional Hausdorff measure on \((\X,\sfd)\) will be denoted by \(\mathcal H^k\) or \(\mathcal H^k_\X\).
\medskip

In this paper, we will consider a distinguished class of metric measure spaces, called \emph{\(1\)-PI spaces}; see, for instance,
\cite{HKST15} and the references therein. The precise definition of a \(1\)-PI space that we shall adopt throughout this work
is the following.
\begin{definition}[\(1\)-PI space]\label{def:PI}
Let \((\X,\sfd,\mm)\) be a metric measure space.
\begin{itemize}
\item[\(\rm i)\)] We say that \(\X\) is \emph{semilocally doubling} if for any given point \(p\in\X\) there exists a function
\(C_D=C_D[p]\colon(0,+\infty)\to(1,+\infty)\) such that
\[
\mm(B_\X(x,2r))\leq C_D(R)\mm(B_\X(x,r))\quad\text{ for every }x\in B_\X(p,R)\text{ and }0<r<R.
\]
\item[\(\rm ii)\)] We say that \(\X\) supports a \emph{semilocal \(1\)-Poincar\'{e} inequality} if there exist
a constant \(\lambda\geq 1\), and a function \(C_P=C_P[p]\colon(0,+\infty)\to(0,+\infty)\) for every \(p\in\X\), such that
\[
\int_{B_\X(x,r)}|f-[f]_{B_\X(x,r)}|\,\d\mm\leq C_P(R)r\int_{B_\X(x,\lambda r)}\lip(f)\,\d\mm
\]
for every \(x\in B_\X(p,R)\), \(0<r<R\) and \(f\in\LIP(\X)\), where \([f]_{B_\X(x,r)}\coloneqq\fint_{B_\X(x,r)}f\,\d\mm\).
\item[\(\rm iii)\)] We say that \(\X\) is a \emph{\(1\)-PI space} if it is semilocally doubling and it supports
a semilocal \(1\)-Poincar\'{e} inequality.
\end{itemize}
\end{definition}
The terminology `semilocal' is inspired by \cite{BBsemilocal}, although the definition adopted therein is slightly different.
\subsection{Metric BV functions and sets of finite perimeter}
Let \((\X,\sfd,\mm)\) be a metric measure space. Following \cite{Mir03}, given a locally integrable function
\(f\colon\X\to\R\) and an open set \(\Omega\subseteq\X\), we define the \emph{total variation} of \(f\) in \(\Omega\) as
\[
|Df|(\Omega)\coloneqq\inf\bigg\{\liminf_{n\to\infty}\int_\Omega\lip(f_n)\,\d\mm\;\bigg|\;
(f_n)_n\subseteq\LIP_{loc}(\Omega),\,f_n\to f|_\Omega\text{ locally in }L^1\bigg\}.
\]
If for any \(x\in\X\) there exists \(r_x>0\) such that \(|Df|(B_\X(x,r_x))<+\infty\), then we say that \(f\)
is \emph{of locally bounded variation}, and the set-function \(\Omega\mapsto|Df|(\Omega)\) can be uniquely
extended to an outer regular, locally finite Borel measure \(|Df|\) on \(\X\). We define the space \(BV(\X)\) as
\[
BV(\X)\coloneqq\big\{f\in L^1(\X)\;\big|\;|Df|(\X)<+\infty\big\}.
\]
A Borel set \(E\subseteq\X\) is called a \emph{set of locally finite perimeter} if its characteristic function
\(\1_E\) is of locally bounded variation. We call \(P_\X(E,\cdot)\coloneqq|D\1_E|\) the
\emph{perimeter measure} of \(E\). When \(P_\X(E)\coloneqq P_\X(E,\X)<+\infty\),
we say that \(E\) is \emph{of finite perimeter}. The \emph{metric Fleming--Rishel coarea formula} states that,
for any \(f\in L^1(\X)\), the function \(\R\ni t\mapsto P_\X(\{f>t\})\) is Borel and
\[
|Df|(\X)=\int_\R P_\X(\{f>t\})\,\d t.
\]
In particular, if \(f\in BV(\X)\), then \(\{f>t\}\) is a set of finite perimeter for
\(\mathscr L^1\)-a.e.\ \(t\in\R\). It is also straightforward to check that if \(f\in\LIP_c(\X)\),
then \(f\in BV(\X)\) and \(|Df|(\X)\leq\int\lip(f)\,\d\mm\).
\medskip

Starting from \cite{Mir03,amb00,amb01}, the theory of BV functions and sets of finite perimeter has been
extensively developed in the setting of \(1\)-PI spaces, where a rather sophisticated theory is now available.
Let us recall a result in this framework that will play a role in the sequel; further results will be recalled
as needed. If \((\X,\sfd,\mm)\) is a \(1\)-PI space and \(E\subseteq\X\) is a set of locally finite perimeter,
then the perimeter measure \(P_\X(E,\cdot)\) is concentrated on the \emph{essential boundary} of \(E\),
which is defined as
\[
\partial^* E\coloneqq\bigg\{x\in\X\;\bigg|\;\limsup_{r\searrow 0}\frac{\mm(B_\X(x,r)\cap E)}{\mm(B_\X(x,r))},
\limsup_{r\searrow 0}\frac{\mm(B_\X(x,r)\setminus E)}{\mm(B_\X(x,r))}>0\bigg\};
\]
see \cite{amb01}.
\subsection{\texorpdfstring{\({\sf RCD}\)}{RCD} spaces}\label{s:RCD}
We assume the reader is familiar with the theory of \({\sf CD}(K,N)\) and \({\sf RCD}(K,N)\) metric measure spaces,
where \(K\in\R\) and \(N\in(1,\infty]\); see \cite{Lott-Villani09,Sturm06I,Sturm06II,Ambrosio_2014,Gigli12}.
We recall that a \({\sf RCD}(K,n)\) space \((\X,\sfd,\mm)\), for some \(K\in\R\) and \(n\in\N\) with \(n\geq 2\), is said to
be a \emph{non-collapsed \({\sf RCD}(K,n)\) space} (or, for short, a \({\sf ncRCD}(K,n)\) space) provided \(\mm=\mathcal H^n\);
see \cite{DePhilippisGigli2018}.
\medskip

In the remainder of this section, we collect several definitions and results concerning \({\sf CD}\) and \({\sf RCD}\)
spaces that we will need in the sequel.
\medskip

\noindent\textbf{One-dimensional \({\sf CD}(K,N)\) densities.}
We recall the notion of \({\sf CD}\) density \cite[Definition A.1]{CavallettiMilman}:
\begin{definition}
Let \(K\in\R\) and \(N\in(1,\infty]\). A function \(h\colon I\to[0,+\infty)\) defined on some closed
interval \(I\subseteq\R\) is called a \emph{\({\sf CD}(K,N)\) density} if for every \(t,s\in I\) it holds that
\begin{equation}\label{eq:def_CD_density}
h((1-\lambda)t+\lambda s)^{\frac{1}{N-1}}\geq
\sigma_{K,N-1}^{(1-\lambda)}(|s-t|)h(t)^{\frac{1}{N-1}}+\sigma_{K,N-1}^{(\lambda)}(|s-t|)h(s)^{\frac{1}{N-1}}\qquad\forall\lambda\in[0,1].
\end{equation}
\end{definition}

The coefficients \(\sigma_{K,N-1}^{(\lambda)}\) appearing in \eqref{eq:def_CD_density} are defined as follows.
First, we set
\[
D_{K,N-1}\coloneqq\left\{\begin{array}{ll}
\pi/\sqrt{K/(N-1)}\\
+\infty
\end{array}\quad\begin{array}{ll}
\text{ if }K>0\text{ and }N<\infty,\\
\text{ otherwise.}
\end{array}\right.
\]
The function \(\sigma_{K,N-1}^{(\lambda}\colon[0,+\infty)\to[0,+\infty]\) is then defined as
\[
\sigma_{K,N-1}^{(\lambda)}(\theta)\coloneqq\left\{\begin{array}{lll}
\sin(\lambda\theta\sqrt{K/(N-1)})/\sin(\theta\sqrt{K/(N-1)})\\
\lambda\\
\sinh(\lambda\theta\sqrt{-K/(N-1)})/\sinh(\theta\sqrt{-K/(N-1)})
\end{array}\quad\begin{array}{lll}
\text{ if }K>0\text{ and }N<\infty,\\
\text{ if }K=0\text{ or }N=\infty,\\
\text{ if }K<0\text{ and }N<\infty\\
\end{array}\right.
\]
for every \(\theta\in(0,D_{K,N-1})\), while \(\sigma_{K,N-1}^{(\lambda)}(0)\coloneqq \lambda\),
and \(\sigma_{K,N-1}^{(\lambda)}(\theta)\coloneqq+\infty\) for every \(\theta\geq D_{K,N-1}\).
\medskip

In the limit case \(N=\infty\), the condition \eqref{eq:def_CD_density} is to be interpreted as
\[
\log h((1-\lambda)t+\lambda s)\geq(1-\lambda)\log h(t)+\lambda\log h(s)+\frac{K}{2}\lambda(1-\lambda)|s-t|^2
\qquad\forall\lambda\in[0,1].
\]
Let us collect some more properties of \({\sf CD}(K,N)\) densities, which are either established in
\cite[Appendix A]{CavallettiMilman} or follow readily from it:
\begin{itemize}
\item Every \({\sf CD}(K,N)\) density \(h\colon I\to[0,+\infty)\) is locally Lipschitz and strictly positive
in the interior of \(I\).
\item The condition \eqref{eq:def_CD_density} can be equivalently stated by saying that
\(g\coloneqq h^{\frac{1}{N-1}}\) (interpreted as \(g\coloneqq\log h\) if \(N=\infty\)) is
\emph{\(K/(N-1)\)-concave}. It follows that \(g\) (and thus \(h\)) has finite one-sided limits
at the endpoints of \(I\), if any. Therefore, there exists a unique continuous function \(\bar h\colon I\to[0,+\infty)\)
that agrees with \(h\) in the interior of \(I\), and such function \(\bar h\) is a \({\sf CD}(K,N)\) density as well.
\item A locally integrable function \(h\colon I\to[0,+\infty)\) is (a.e.\ equal to) a \({\sf CD}(K,N)\) density if and only if
\(g\coloneqq h^{\frac{1}{N-1}}\) satisfies
\begin{equation}\label{eq:distrib_equiv_CD-density}
D^2g+\frac{K}{N-1}g\mathscr L^1\leq 0\quad\text{ in the distributional sense in }\mathring I,
\end{equation}
interpreted as \(D^2\log h+K\mathscr L^1\leq 0\) if \(N=\infty\).
\item Given a fully-supported locally finite Borel measure \(\mu\) on a closed interval \(I\), it holds that
\((I,|\cdot|,\mu)\) is an \({\sf RCD}(K,N)\) space if and only if \(\mu\ll\mathscr L^1\) and there exists a
representative \(h\) of the Radon--Nikod\'{y}m derivative \(\frac{\d\mu}{\d\mathscr L^1}\) that is a
\({\sf CD}(K,N)\) density.
\end{itemize}
\smallskip

\noindent\textbf{Boundary of a \({\sf ncRCD}\) space.}
Throughout the remainder of this section, we assume that \((\X,\sfd,\mm)\) is a \({\sf ncRCD}(K,n)\) space,
for some \(K\in\R\) and \(n\in\N\) with \(n\geq 2\). The \emph{regular set} \(\mathcal R(\X)\) of \(\X\) is defined as
the set of all points \(x\in\X\) for which all the pointed-Gromov--Hausdorff tangents to \(\X\) at \(x\) are isometric to \(\R^n\).
Given any point \(x\in\X\), it holds that
\begin{equation}\label{eq:equiv_reg_pt}
x\in\mathcal R(\X)\quad\Longleftrightarrow\quad \theta_n(x)\coloneqq \lim_{r\searrow 0}\frac{\mm(B_\X(x,r))}{\omega_n r^n}=1,
\end{equation}
where \(\omega_n\) stands for the volume of the unit ball in \(\R^n\); see \cite[Corollary 1.7]{DePhilippisGigli2018}.
By the lower semicontinuity of the \(n\)-dimensional density $\theta_n$ and the fact that \(\mm(\X\setminus\mathcal R(\X))=0\), it follows that
\begin{equation}\label{eq:dens_at_most_1}
\lim_{r\searrow 0}\frac{\mm(B_\X(x,r))}{\omega_n r^n}\leq 1\quad\text{ for every }x\in\X,
\end{equation}
where the limits exists by the Bishop-Gromov monotonicity.
We denote by \(\mathcal S(\X)\coloneqq\X\setminus\mathcal R(\X)\) the \emph{singular set} of \(\X\). The singular set can be stratified as
\[
\mathcal S^0(\X)\subseteq\mathcal S^1(\X)\subseteq\ldots\subseteq\mathcal S^{n-1}(\X)=\mathcal S(\X),
\]
where \(\mathcal S^k(\X)\) is the set of all points \(x\in\X\) such that no pointed-Gromov--Hausdorff tangent cone to \(\X\) at \(x\)
splits off a factor \(\R^{k+1}\). Following \cite{DePhilippisGigli2018}, we define the \emph{boundary} of \(\X\) as
\[
\partial\X\coloneqq\overline{\mathcal S^{n-1}(\X)\setminus\mathcal S^{n-2}(\X)}.
\]
It is a consequence of \cite[Theorem 1.4(iii)]{BrueNaberSemola20} that every the \(n\)-dimensional density of \(\X\) at every
point of \(\mathcal S^{n-1}(\X)\setminus\mathscr S^{n-2}(\X)\) is \(\frac{1}{2}\). By the lower semicontinuity of the density,
one can deduce that
\[
\partial\X\setminus(\mathcal S^{n-1}(\X)\setminus\mathcal S^{n-2}(\X))\subseteq\mathcal S^{n-2}(\X),
\]
which implies that \({\rm dim}_{\mathcal H}(\partial\X\setminus(\mathcal S^{n-1}(\X)\setminus\mathcal S^{n-2}(\X)))\leq n-2\) and thus accordingly
\begin{equation}\label{eq:bdry_and_1/2density}
\mathcal H^{n-1}(\partial\X\setminus(\mathcal S^{n-1}(\X)\setminus\mathcal S^{n-2}(\X)))=0.
\end{equation}
The results of \cite{BrueNaberSemola20} also guarantee that the measure \(\mathcal H^{n-1}|_{\partial\X}\) is locally finite. We denote by
\[
\X^\circ\coloneqq\X\setminus\partial\X
\]
the \emph{interior} of \(\X\).
\medskip

\noindent\textbf{\(1\)-PI condition.} The space \((\X,\sfd,\mm)\) is a \(1\)-PI space with \(\lambda=1\).
It is in fact \emph{uniformly semilocally doubling} and it supports a \emph{uniform semilocal \(1\)-Poincar\'{e} inequality},
meaning that \(C_D\) and \(C_P\) are independent of the point \(p\in\X\). Moreover, it holds that \(C_D=C_D[K,n]\) and \(C_P=C_P[K,n]\).
\medskip

\noindent
\textbf{Semilocal Ahlfors regularity.} For any \(p\in\X\), there exists a monotone non-decreasing function
\(a=a[p]\colon(0,+\infty)\to[1,+\infty)\) such that
\begin{equation}\label{eq:ncRCD_Ahlfors_reg}
\frac{1}{a(R)}r^n\leq\mm(B_\X(x,r))\leq a(R)r^n\quad\text{ for every }0<r<R\text{ and }x\in B_\X(p,R).
\end{equation}
The above property readily follows from the results of \cite{DePhilippisGigli2018}.
\medskip

\noindent\textbf{Isoperimetric inequality.}
For any \(p\in\X\), there exists \(C_I=C_I[p]\colon(0,+\infty)\to(0,+\infty)\) such that
\[
\min\{\mm(B_\X(x,r)\cap E),\mm(B_\X(x,r)\setminus E)\}\leq C_I(R)rP_\X(E,B_\X(x,r))
\]
for every \(x\in B_\X(p,R)\), \(0<r<R\) and \(E\subseteq\X\) of locally finite perimeter. See \cite{Mir03}.
\medskip

\noindent
\textbf{Upper boundary density estimate.}
For any \(p\in\X\), there exists \(A=A[p]\colon(0,+\infty)\to(0,+\infty)\) such that
\begin{equation}\label{eq:upper boundary density estimate}
    \mathcal H^{n-1}(\partial\X\cap B_\X(x,r))\leq A(R)r^{n-1}\quad\text{ for every }
x\in\partial\X\cap B_\X(p,R)\text{ and }0<r<R.
\end{equation}
The above property was proved in \cite[Theorem 1.4(ii)]{BrueNaberSemola20}.
\medskip

\noindent\textbf{Double of a \({\sf ncRCD}\) space.}
From now we assume also that the boundary $\partial \X$ is non-empty.
The \emph{double} of \((\X,\sfd,\mm)\) along its boundary is the metric measure space \((\hat\X,\hat\sfd,\hat\mm)\) that is defined
as follows. Letting \(\X_1^\circ=\X_2^\circ\coloneqq\X^\circ\), we set
\[
\hat\X\coloneqq\partial\X\sqcup\X_1^\circ\sqcup\X_2^\circ.
\]
We identify \(\partial\X\cup\X_1^\circ\) with \(\X\). We also denote \(\tilde\X\coloneqq\partial\X\cup\X_2^\circ\),
and we equip it with the distance \(\tilde\sfd\) and the measure \(\tilde\mm\) coming from \((\X,\sfd,\mm)\).
We then equip \(\hat\X\) with the distance
\[
\hat\sfd(x,y)\coloneqq\left\{\begin{array}{llll}
\inf_{z\in\partial\X}(\sfd(x,z)+\tilde\sfd(z,y))\\
\inf_{z\in\partial\X}(\tilde\sfd(x,z)+\sfd(z,y))\\
\sfd(x,y)\\
\tilde\sfd(x,y)
\end{array}\quad\begin{array}{llll}
\text{ if }x\in\X\text{ and }y\in\tilde\X,\\
\text{ if }x\in\tilde\X\text{ and }y\in\X,\\
\text{ if }x\in\X\text{ and }y\in\X,\\
\text{ if }x\in\tilde\X\text{ and }y\in\tilde\X
\end{array}\right.
\]
and with the measure
\[
\hat\mm(E)\coloneqq\mm(E\cap\X)+\tilde\mm(E\cap\tilde\X)\quad\text{ for every Borel set }E\subseteq\hat\X.
\]
Since \(\mm(\partial\X)=\tilde\mm(\partial\X)=0\), it holds that \(\hat\mm|_\X=\mm\) and \(\hat\mm|_{\tilde\X}=\tilde\mm\).
\begin{remark}{\rm
Observe that
\[
\hat\mm=\mathcal H^n_{\hat\X}.
\]
Indeed, it holds that \(\mathcal H^n_{\hat\X}|_\X=\mathcal H^n_\X\) and \(\mathcal H^n_{\hat\X}|_{\tilde\X}=\mathcal H^n_{\tilde\X}\),
whence it follows that
\[
\hat\mm(E)=\mm(E\cap\X^\circ)+\tilde\mm(E\cap\tilde\X)=\mathcal H^n_\X(E\cap\X^\circ)+\mathcal H^n_{\tilde\X}(E\cap\tilde\X)
=\mathcal H^n_{\hat\X}(E)
\]
for every Borel set \(E\subseteq\hat\X\), thus proving the claim.
\fr}\end{remark}
\begin{remark}\label{rmk:balls_centered_at_bdry}{\rm
It is straightforward to check that
\begin{equation}\label{eq:balls_centered_at_bdry}
B_{\hat\X}(x,r)=B_\X(x,r)\cup B_{\tilde\X}(x,r)\quad\text{ for every }x\in\partial\X=\partial\tilde\X\text{ and }r>0.
\end{equation}
In particular, it holds that
\[
\hat\mm(B_{\hat\X}(x,r))=\mm(B_\X(x,r))+\tilde\mm(B_{\tilde\X}(x,r))\quad\text{ for every }x\in\partial\X\text{ and }r>0,
\]
thanks to \eqref{eq:balls_centered_at_bdry} and to the fact that \(B_\X(x,r)\cap B_{\tilde\X}(x,r)=B_{\hat\X}(x,r)\cap\partial\X\).
\fr}\end{remark}
\begin{lemma}[Semilocal Ahlfors regularity of \(\hat\X\)]\label{lem:ahlfors of double}
Fix \(p\in\hat\X\). Then it holds that
\[
\frac{1}{a(R)}r^n\leq\hat\mm(B_{\hat\X}(x,r))\leq2a(2R)r^n\quad\text{ for every }0<r<R\text{ and }x\in B_{\hat\X}(p,R).
\]
In particular, \(\hat\X\) is semilocally doubling.
\end{lemma}
\begin{proof}
Take \(x\in B_{\hat\X}(p,R)\). For the lower bound, observe that if \(x\in\X\), then
\(B_\X(x,r)\subseteq B_{\hat\X}(x,r)\) by Remark \ref{rmk:balls_centered_at_bdry}, thus accordingly from \eqref{eq:ncRCD_Ahlfors_reg}
\[
\hat\mm(B_{\hat\X}(x,r))\geq\hat\mm(B_\X(x,r))=\mm(B_\X(x,r))\geq\frac{1}{a(R)}r^n.
\]
Similarly for \(x\in\tilde\X\). Let us now pass to the verification of the upper bound.
If \(\hat\sfd(x,\partial\X)\geq r\), then either \(B_{\hat\X}(x,r)=B_\X(x,r)\)
or \(B_{\hat\X}(x,r)=B_{\tilde X}(x,r)\). In both cases, the semilocal upper Ahlfors regularity of \(\X\)
(and \(\tilde\X\)) ensures that \(\hat\mm(B_{\hat\X}(x,r))\leq a(R)r^n\). Let us now consider the case
where \(\hat\sfd(x,\partial\X)<r\). If \(x\in\X\), then we denote by \(\tilde x\in\tilde\X\) the point corresponding
to \(x\). It can be readily checked that \(B_{\hat\X}(x,r)\subseteq B_\X(x,2r)\cup B_{\tilde\X}(\tilde x,2r)\),
whence it follows that
\[
\hat\mm(B_{\hat\X}(x,r))\leq\mm(B_\X(x,2r))+\tilde\mm(B_{\tilde\X}(\tilde x,2r))\leq 2a(2R)r^n.
\]
Similarly for \(x\in\tilde\X\). All in all, the statement is achieved.
\end{proof}
\subsection{Localisation along transport rays}
In this section, our presentation is based on \cite{Ca:Mo:20}.
\medskip

Let \((\X,\sfd,\mm)\) be a proper geodesic metric measure space with \({\rm spt}(\mm)=\X\).
Let \(u\colon\X\to\R\) be a \(1\)-Lipschitz function. The \emph{transport relation} \(R_u\) is
defined as \(R_u\coloneqq\Gamma_u\cup\Gamma_u^{-1}\), where we set
\[\begin{split}
\Gamma_u&\coloneqq\big\{(x,y)\in\X\times\X\;\big|\;u(x)-u(y)=\sfd(x,y)\big\},\\
\Gamma_u^{-1}&\coloneqq\big\{(x,y)\in\X\times\X\;\big|\;u(y)-u(x)=\sfd(x,y)\big\}.
\end{split}\]
The \emph{transport set} \(\mathcal T_u\) is defined as
\[
\mathcal T_u\coloneqq\big\{x\in\X\;\big|\;(x,y)\in R_u\text{ for some }y\in\X\text{ with }y\neq x\big\}.
\]
The sets \(A_+\) and \(A_-\) of \emph{forward} and \emph{backward branching points}, respectively, are given by
\[\begin{split}
A_+&\coloneqq\big\{x\in\mathcal T_u\;\big|\;(z,w)\notin R_u\text{ for some }z,w\in\X\text{ with }(x,z),(x,w)\in\Gamma_u\big\},\\
A_-&\coloneqq\big\{x\in\mathcal T_u\;\big|\;(z,w)\notin R_u\text{ for some }z,w\in\X\text{ with }(x,z),(x,w)\in\Gamma_u^{-1}\big\}.
\end{split}\]
The \emph{non-branched transport set} \(\mathcal T_u^{nb}\) is then defined as
\[
\mathcal T_u^{nb}\coloneqq\mathcal T_u\setminus(A_+\cup A_-).
\]
The equivalence classes \(\{\X_\alpha^u\}_{\alpha\in Q}\) of the \emph{non-branched transport relation}
\(R_u^{nb}\coloneqq R_n\cap(\mathcal T_u^{nb}\times\mathcal T_u^{nb})\) are subsets of \(\X\) that are isometric
to closed intervals in \(\R\). For any \(\alpha\in Q\), we can thus find a closed interval \(I_\alpha^u\subseteq\R\)
and an isometry \(\gamma_\alpha^u\colon I_\alpha^u\to\X\) such that \(\gamma_\alpha^u(I_\alpha^u)=\X_\alpha^u\).
The non-branched transport set \(\mathcal T_u^{nb}\) is Borel, thus it makes sense to consider the
restricted Borel measure \(\mm|_{\mathcal T_u^{nb}}\). The Disintegration Theorem ensures that \(\mm|_{\mathcal T_u^{nb}}\)
admits a disintegration with respect to the non-branching transport relation \(R_u^{nb}\), as stated in the following result,
which is taken from \cite[Theorem 3.4]{Ca:Mo:20}. We denote by \(\mathcal M_+(\X)\) the space of all non-negative Radon
measures on \(\X\).
\begin{theorem}
There exist a \(\sigma\)-algebra \(\mathcal Q\) on \(Q\), a probability measure \(\mathfrak q\) on \((Q,\mathcal Q)\),
and a mapping \(Q\ni\alpha\mapsto\mm_\alpha^u\in\mathcal M_+(\X)\) such that the following conditions are verified:
\begin{itemize}
\item[\(\rm i)\)] \(Q\ni\alpha\mapsto\mm_\alpha^u(B)\) is \(\mathfrak q\)-measurable for every \(\mm\)-measurable set \(B\subseteq\X\).
\item[\(\rm ii)\)] \(\mm_\alpha^u\) is concentrated on \(\X_\alpha^u\) for \(\mathfrak q\)-a.e.\ \(\alpha\in Q\).
\item[\(\rm iii)\)] For any \(\mm\)-measurable function \(f\colon\X\to[0,+\infty)\), it holds that
\[
\int_{\mathcal T^{nb}_u}f\,\d\mm=\int_Q\int f\,\d\mm_\alpha^u\,\d\mathfrak q(\alpha).
\]
\end{itemize}
Moreover, the above disintegration is \(\mathfrak q\)-essentially unique.
\end{theorem}

To denote the disintegration described above, we shall use the concise expression
\[
\mm|_{\mathcal T^{nb}_u}=\int_Q\mm_\alpha^u\,\d\mathfrak q(\alpha),
\]
and we shall refer to it as the \emph{needle decomposition} of \(\mm|_{\mathcal T^{nb}_u}\) induced by \(u\).
\medskip

We assume in addition that \((\X,\sfd,\mm)\) is a \({\sf RCD}(K,N)\) space, for \(K\in\R\) and \(N\in(1,\infty)\).
Then
\[
\mm(\mathcal T_u\setminus\mathcal T^{nb}_u)=0
\]
by \cite[Lemma 3.5]{Ca:Mo:20}. We also recall the following characterisation of \({\sf RCD}(K,N)\) spaces, established
in \cite[Main Theorem 1.1]{CavallettiMilman} (see also \cite[Theorem 5.1]{CavallettiMondino2017} and \cite[Theorem 3.6]{Ca:Mo:20}).
\begin{theorem}[One-dimensional localisation characterisation of \({\sf RCD}\)]\label{thm:1D_char_RCD}
Let \((\X,\sfd,\mm)\) be a metric measure space. Let \(K\in\R\) and \(N\in(1,\infty)\) be given.
Then the following conditions are equivalent:
\begin{itemize}
\item[\(\rm i)\)] \((\X,\sfd,\mm)\) is an \({\sf RCD}(K,N)\) space.
\item[\(\rm ii)\)] \((\X,\sfd,\mm)\) is infinitesimally Hilbertian \cite[Definition 4.19]{Gigli12} and
essentially non-branching, and for any \(1\)-Lipschitz function \(u\colon\X\to\R\), the needle decomposition
\(\mm|_{\mathcal T^{nb}_u}=\int_Q\mm_\alpha^u\,\d\mathfrak q(\alpha)\) of \(\mm|_{\mathcal T^{nb}_u}\)
induced by \(u\) is such that \((I_\alpha^u,|\cdot|,\mm_\alpha^u)\) is an \({\sf CD}(K,N)\) space
for \(\mathfrak q\)-a.e.\ \(\alpha\in Q\).
\end{itemize}
In particular, if \({\rm ii)}\) holds, then for \(\mathfrak q\)-a.e.\ \(\alpha\in Q\) we have that
\[
\mm_\alpha^u=(\gamma_\alpha^u)_\#(h_\alpha^u\mathscr L^1|_{I_\alpha^u})\quad\text{ for some continuous }
{\sf CD}(K,N)\text{ density }h_\alpha^u\colon I_\alpha^u\to[0,+\infty).
\]
\end{theorem}

Under the above assumptions, for every \(\mm\)-measurable function \(f\colon\X\to[0,+\infty)\) it holds that
\[
\int_{\mathcal T_u}f\,\d\mm=\int_Q\int_{I_\alpha^u}h_\alpha^u(t)f(\gamma_\alpha^u(t))\,\d t\,\d\mathfrak q(\alpha).
\]

Let us next consider the case where \((\X,\sfd,\mm)\) is a \({\sf ncRCD}(K,n)\) space for some \(K\in\N\) and
\(n\in\N\) with \(n\geq 2\), $\partial \X \neq \varnothing$, and \(u=\sfd_{\partial\X}\), where the function \(\sfd_{\partial\X}\) is defined as
\[
\sfd_{\partial\X}(x)\coloneqq\sfd(x,\partial\X)\quad\text{ for every }x\in\X.
\]
For brevity, we write \(\mathcal T_{\partial\X}\) instead of \(\mathcal T_{\sfd_{\partial\X}}\), and so on.
As observed at the beginning of \cite[Section 4.3]{Ca:Mo:20}, it holds that
\(\X^\circ=\X\setminus{\partial\X}=\{\sfd_{\partial\X}>0\}\subseteq\mathcal T_{\partial\X}\).
In particular, since \(\mm(\partial\X)=0\), we have that
\[
\mathcal T_{\partial\X}^{nb}=\mathcal T_{\partial\X}=\X\quad\text{ up to }\mm\text{-null sets.}
\]
By \cite[Remark 4.12]{Ca:Mo:20}, we deduce that the needle decomposition
\(\mm=\int_Q(\gamma_\alpha^{\partial\X})_\#(h_\alpha^{\partial\X}\mathscr L^1|_{I_\alpha^{\partial\X}})\,\d\mathfrak q(\alpha)\)
of \(\mm\) induced by \(\sfd_{\partial\X}\) satisfies \(\sup(I_\alpha^{\partial\X})<+\infty\) for
\(\mathfrak q\)-a.e.\ \(\alpha\in Q\), so that \(\sup(I_\alpha^{\partial\X})=\max(I_\alpha^{\partial\X})\)
and \(\sfd_{\partial\X}(\max(I_\alpha^{\partial\X}))=0\), which means that
\[
\gamma_\alpha^{\partial\X}(\max(I_\alpha^{\partial\X}))\in\partial\X\quad\text{ for \(\mathfrak q\)-a.e.\ }\alpha\in Q.
\]
In view of the properties discussed above, we may assume without loss of generality that
\begin{equation}\label{eq:values_needles_bdry}
\sup(I_\alpha^{\partial\X})=\max(I_\alpha^{\partial\X})=0,\qquad\gamma_\alpha^{\partial\X}(0)\in\partial\X
\quad\text{ for }\mathfrak q\text{-a.e.\ }\alpha\in Q.
\end{equation}
\section{Geodesically convex sets have locally finite perimeter}\label{s:convex_are_FP}
In this brief section, we prove that every closed, geodesically convex subset \(C\) of a \({\sf ncRCD}(K,n)\) space
\((\X,\sfd,\mm)\), for some \(K\in\R\) and \(n\in\N\) with \(n\geq 2\), is a set of locally finite perimeter.
We recall that \(C\) is said to be \emph{geodesically convex} if every two points in \(C\) are joined by a geodesic   entirely
contained in \(C\). Observe that if \(\mm(C)>0\), then \((C,\sfd|_{C\times C},\mm|_C)\) is a \({\sf ncRCD}(K,n)\) space.
Indeed, \((C,\sfd|_{C\times C},\mm|_C)\) is a \({\sf RCD}(K,n)\) space and \(\mm|_C=\mathcal H^n_\X|_C=\mathcal H^n_C\).
The fact that \((C,\sfd|_{C\times C},\mm|_C)\) is a \({\sf RCD}(K,n)\) space is justified by observing that it is infinitesimally Hilbertian,
since $(C,\sfd|_{C\times C},\mm|_C)$ is strongly $\mm$-rectifiable and applying \cite[Theorem 5.1]{GigliPasqualetto22} (the reflexivity of $W^{1,2}(\X)$
follows from \cite{ACM14} and the doubling property), while the $CD(K,n)$ condition follows as in \cite[Proposition 7.7]{AmbrosioMondinoSavare13-2}. 
\medskip

We begin with an auxiliary result:
\begin{lemma}\label{lem:comparison_bdry_convex}
Assume that \(\mm(C)>0\). Then it holds that
\begin{equation}\label{eq:comparison_bdry_convex_cl1}
\partial^*C\subseteq\mathcal S(C),
\end{equation}
where \(\mathcal S(C)\) denotes the singular set of \(C\) regarded as a \({\sf ncRCD}(K,n)\) space. In particular,
\begin{equation}\label{eq:comparison_bdry_convex_cl2}
\partial^* C\subseteq\partial C\quad\text{ up to }\mathcal H^{n-1}\text{-null sets,}
\end{equation}
where \(\partial C\) denotes the boundary of \(C\) regarded as a \({\sf ncRCD}(K,n)\) space.
\end{lemma}
\begin{proof}
To prove \eqref{eq:comparison_bdry_convex_cl1}, we argue by contradiction: suppose that \(\partial^* C\cap\mathcal R(C)\neq\varnothing\), where
\(\mathcal R(C)\) denotes the regular set of \(C\) regarded as a \({\sf ncRCD}(K,n)\) space. Choose any point \(x\in\partial^* C\cap\mathcal R(C)\).
Letting \(\lambda\coloneqq\liminf_{r\searrow 0}\mm(B_\X(x,r)\cap C)/\mm(B_\X(x,r))<1\), and recalling \eqref{eq:equiv_reg_pt} and
\eqref{eq:dens_at_most_1}, we get
\[
1\geq\lim_{r\searrow 0}\frac{\mm(B_\X(x,r))}{\omega_n r^n}
\geq\lim_{r\searrow 0}\frac{\mm(B_\X(x,r)\cap C)}{\omega_n r^n}\limsup_{r\searrow 0}\frac{\mm(B_\X(x,r))}{\mm(B_\X(x,r)\cap C)}=\frac{1}{\lambda}>1,
\]
which leads to a contradiction. Accordingly, \eqref{eq:comparison_bdry_convex_cl1} is proved. Since \(\partial C=\mathcal S(C)\)
up to \(\mathcal H^{n-1}\)-null sets by \eqref{eq:bdry_and_1/2density}, we deduce from \eqref{eq:comparison_bdry_convex_cl1} that
\eqref{eq:comparison_bdry_convex_cl2} holds.
\end{proof}
\begin{theorem}\label{thm:ConvexSetPer}
Let \((\X,\sfd,\mm)\) be a \({\sf ncRCD}(K,n)\) space, for some \(K\in\R\) and \(n\in\N\) with \(n\geq 2\).
Let \(C\subseteq\X\) be a closed, geodesically convex set. Then \(C\) is a set of locally finite perimeter.
\end{theorem}
\begin{proof}
If \(\mm(C)=0\), then \(C\) has null perimeter. Thus, assume that \(\mm(C)>0\). Since the boundary \(\partial C\) of the
\({\sf ncRCD}(K,n)\) space \(C\) has locally finite \(\mathcal H^{n-1}\)-measure, it follows from Lemma \ref{lem:comparison_bdry_convex}
that also \(\partial^* C\) has locally finite \(\mathcal H^{n-1}\)-measure.
By Federer's characterisation of sets of finite perimeter proved by Lahti for \(1\)-PI spaces \cite{lahti2020federer},
we conclude that \(C\) is a set of locally finite perimeter.
\end{proof}
\begin{corollary}\label{cor:ConvexSetPer}
Let \((\X,\sfd,\mm)\) be a \({\sf ncRCD}(K,n)\) space whose double \((\hat\X,\hat\sfd,\hat\mm)\) is a \(1\)-PI space.
Let \(C\subseteq\hat\X\) be a closed, geodesically convex set. Then \(C\) is a set of locally finite perimeter in \(\hat\X\).
In particular, \(\X\) is a set of locally finite perimeter in \(\hat\X\).
\end{corollary}
\begin{proof}
Note that \(C\cap\X\) and \(C\cap\tilde\X\) are closed, geodesically convex subsets of \(\X\) and \(\tilde\X\), respectively.
Lemma \ref{lem:comparison_bdry_convex} ensures that \(\partial^*_\X(C\cap\X)\subseteq\partial(C\cap\X)\) and
\(\partial^*_{\tilde\X}(C\cap\tilde\X)\subseteq\partial(C\cap\tilde\X)\) up to \(\mathcal H^{n-1}\)-null sets.
Hence, \(\partial^*_{\hat\X}C\subseteq\partial(C\cap\X)\cup\partial(C\cap\tilde\X)\cup\partial\X\)
up to \(\mathcal H^{n-1}\)-null sets. Since the latter set has locally finite \(\mathcal H^{n-1}\)-measure,
Federer's criterion \cite{lahti2020federer} ensures that \(C\) is of locally finite perimeter in \(\hat\X\).
\end{proof}
\section{Poincar\'{e} inequalities and boundary density estimates}
Throughout this section, we assume that \((\X,\sfd,\mm)\) is a \({\sf ncRCD}(K,n)\) space, for some \(K\in\R\) and \(n\in\N\)
with \(n\geq 2\). We remind that \((\hat\X,\hat\sfd,\hat\mm)\) denotes the double of \((\X,\sfd,\mm)\) along its boundary.
The goal of this section is to prove that the double \(\hat\X\) is a \(1\)-PI space if and only if \(\X\) satisfies either one
of the following two conditions:
\begin{definition}[Boundary Dirichlet \(1\)-Poincar\'{e} inequality]\label{def:BDPI}
We say that \(\X\) supports a \emph{semilocal boundary Dirichlet \(1\)-Poincar\'{e} inequality} (\emph{BDPI}, for short)
if there exist a constant \(\lambda\geq 1\), and  for every
\(p\in\X\) a function \(C_{BDP}=C_{BDP}[p]\colon(0,+\infty)\to(0,+\infty)\), such that
\begin{equation}\label{eq:def_BDP}
\int_{B_\X(x,r)}|f|\,\d\mm\leq C_{BDP}(R)r\int_{B_\X(x,\lambda r)}\lip(f)\,\d\mm
\end{equation}
for every \(0<r<R\), \(x\in\partial\X\cap B_\X(p,R)\) and \(f\in\LIP_c(\X^\circ)\).
\end{definition}
\begin{definition}[Lower boundary density estimate]\label{def:LBDE}
We say that \(\X\) satisfies a \emph{lower boundary density estimate} (\emph{LBDE}, for short) if  for any \(p\in\X\) there exists
\(c_B=c_B[p]\colon(0,+\infty)\to(0,+\infty)\) such that
\begin{equation}\label{eq:boundary-lower}
\mathcal H^{n-1}(\partial \X\cap B_\X(x,r))\geq c_B(R)r^{n-1}\quad\text{ for every }0<r<R\text{ and }x\in\partial\X\cap B_\X(p,R).
\end{equation}
\end{definition}

Our strategy is to prove the following implications:
\[\begin{tikzcd}
& \hat\X\text{ is a \(1\)-PI space} \arrow[dl,Rightarrow,"\text{Thm \ref{thm:PI_to_bdry_est}}"'] & \\
\X\text{ satisfies a LBDE} \arrow[rr,Rightarrow,"\text{Thm \ref{thm:dirichlet}}"'] & & \X\text{ supports a BDPI}
\arrow[ul,Rightarrow,swap,"\text{Thm \ref{thm:BDP_to_PI}}"]
\end{tikzcd}\]
We now turn to the proofs.
\begin{theorem}\label{thm:PI_to_bdry_est}
Assume that \(\hat\X\) supports a semilocal \(1\)-Poincar\'{e} inequality for some \(\hat\lambda\geq 1\) and
\(\hat C_P\), i.e.\ for every \(p\in\hat\X\), \(0<r<R\), \(x\in B_{\hat\X}(p,R)\) and \(f\in\LIP(\hat\X)\) it holds that
\[
\int_{B_{\hat\X}(x,r)}|f-[f]_{B_{\hat\X}(x,r)}|\,\d\hat\mm\leq\hat C_P(R)r\int_{B_{\hat\X}(x,\lambda r)}\lip(f)\,\d\hat\mm.
\]
Then \(\X\) satisfies the lower boundary density estimate \eqref{eq:boundary-lower} for some \(c_B=c_B[\hat\lambda,\hat C_P,\hat a,\hat C_D,p]\).
\end{theorem}
\begin{proof}
Define \(c_B(R)\coloneqq(2\hat\lambda^{n-1}\hat a(R)\hat C_P(R)\hat C_D(2R))^{-1}\) for every \(R>0\).
Fix \(0<r<R\), $p\in  \X$ and \(x\in\partial\X\cap B_{\X}(p,R)\). We can find a sequence \((f_k)_{k\in\N}\) of
Lipschitz functions \(f_k\colon\X\to[0,1]\) such that \(f_k\to\1_\X\) locally in \(L^1(B_{\hat\X}(x,r))\) and
\(\int_{B_{\hat\X}(x,r)}\lip(f_k)\,\d\hat\mm\to P_{\hat\X}(\X,B_{\hat\X}(x,r))\).
Recalling Remark \ref{rmk:balls_centered_at_bdry}, we deduce that
\[
[f_k]_{B_{\hat\X}(x,r/\hat\lambda)}\to[\1_\X]_{B_{\hat \X}(x,r/\hat\lambda)}=\frac{\hat\mm(\X\cap B_{\hat\X}(x,r/\hat\lambda))}{\hat\mm(B_{\hat\X}(x,r/\hat\lambda))}=\frac{1}{2}
\quad\text{ as }k\to\infty,
\]
thus accordingly \(\int_{B_{\hat\X}(x,r/\hat\lambda)}|f_k-[f_k]_{B_{\hat\X}(x,r/\hat\lambda)}|\,\d\hat\mm\) converges, as \(k\to\infty\), to
\[
\int_{B_{\hat\X}(x,r/\hat\lambda)}\bigg|\1_\X-\frac{1}{2}\bigg|\,\d\hat\mm
=\frac{1}{2}\hat\mm(B_{\hat\X}(x,r/\hat\lambda)),
\]
since $|\1_\X-\frac{1}{2}|\equiv \frac12.$
It follows from \cite[Theorem 5.3]{amb01} and \cite[Theorem 4.6]{ambmirpal04} that
\begin{equation}\label{eq:upper_bound_theta}
P_{\hat\X}(\X,B_{\hat\X}(x,r))\leq\hat C_D(2R)\mathcal H^{n-1}(\partial^*_{\hat\X}\X\cap B_{\hat\X}(x,r)).
\end{equation}
Letting \(k\to\infty\) in
\(\int_{B_{\hat\X}(x,r/\hat\lambda)}|f_k-[f_k]_{B_{\hat\X}(x,r/\hat\lambda)}|\,\d\hat\mm\leq\hat C_P(R)\frac{r}{\hat\lambda}\int_{B_{\hat\X}(x,r)}\lip(f_k)\,\d\hat\mm\)
and applying \eqref{eq:upper_bound_theta}, we then obtain that
\begin{equation}\label{eq:PI_to_bdry_est_aux}\begin{split}
\frac{1}{2}\hat\mm(B_{\hat\X}(x,r/\hat\lambda))&\leq\frac{\hat C_P(R)}{\hat\lambda}r P_{\hat\X}(\X,B_{\hat\X}(x,r))\\
&\leq\frac{\hat C_P(R)\hat C_D(2R)}{\hat\lambda}r\mathcal H^{n-1}(\partial^*_{\hat\X}\X\cap B_{\hat\X}(x,r)).
\end{split}\end{equation}
where \(\partial^*_{\hat\X}\X\) denotes the essential boundary of \(\X\) in \(\hat\X\).
Note that \(\partial^*_{\hat\X}\X\subseteq\partial\X\) by Lemma \ref{lem:comparison_bdry_convex} (applied with $C=\X$ and $\X=\hat \X$).
By combining the latter inclusion with the Ahlfors regularity of \(\hat\mm\) in Lemma \ref{lem:ahlfors of double} and with \eqref{eq:PI_to_bdry_est_aux} and using our initial choice of $c_B(R)$
we infer that
\[\begin{split}
r^n&\leq\hat a(R)\hat\lambda^n\hat\mm(B_{\hat\X}(x,r/\hat\lambda))\leq
\frac{1}{c_B(R)}r\mathcal H^{n-1}(\partial^*_{\hat\X}\X\cap B_{\hat\X}(x,r))
\leq\frac{1}{c_B(R)}r\mathcal H^{n-1}(\partial\X\cap B_{\hat\X}(x,r))\\
&=\frac{1}{c_B(R)}r\mathcal H^{n-1}(\partial\X\cap B_\X(x,r)).
\end{split}\]
Rearranging the terms, we finally obtain \eqref{eq:boundary-lower}, as desired.
\end{proof}
\begin{lemma}\label{lem:trace}
Let \(p\in\X\) be given. Then there exist functions \(r_0=r_0[a,p]\colon(0,+\infty)\to(0,+\infty)\)
and \(C_T=C_T[a,C_I,A,p]\colon(0,+\infty)\to(0,+\infty)\) such that
\begin{equation}\label{eq:trace_cl}
\int_{\partial\X\cap B_\X(x,r)}|f|\,\d\mathcal H^{n-1}\leq C_T(R)\int_{B_\X(x,2r)}\lip(f)\,\d\mm
\end{equation}
for every \(R>0\), \(x\in\partial\X\cap B_\X(p,R)\), \(r\in(0,r_0(R))\) and \(f\in\LIP_c(B_\X(x,2r))\).
\end{lemma}
\begin{proof}
Define, for every \(R>0\),
\[\begin{split}
L(R)&\coloneqq\sqrt[n]{2^{n+1}a(2R)^2}\ge 1,\\
r_0(R)&\coloneqq R/L(R)\le R,\\
C_T(R)&\coloneqq 4a(2R)C_I(2R)A(5R)10^{n-1}.
\end{split}\]
Fix \(x\in\partial\X\cap B_\X(p,R)\), \(r\in(0,r_0(R))\) and
\(f\in\LIP_c(B_\X(x,2r))\). The coarea formula ensures that \(\{|f|>t\}\) has finite perimeter
for a.e.\ \(t>0\); fix any such \(t\).
For any \(y\in\{|f|>t\}\cap B_\X(x,r)\cap\partial\X\), it holds that \(\{|f|>t\}\subseteq B_\X(y,2r)\).
Since \(r<r_0(R)\le R\), we also have that \(y\in B_\X(p,2R)\). Finally $L(R)r\le L(R)r_0(R)=R.$ Therefore, we can estimate
\begin{equation}\label{eq:trace_aux1}
\frac{\mm(\{|f|>t\}\cap B_\X(y,L(R)r))}{\mm(B_\X(y,L(R)r))}\leq
\frac{\mm(B_\X(y,2r))}{\mm(B_\X(y,L(R)r))}\leq a(2R)^2\frac{(2r)^n}{(L(R)r)^n}=\frac{1}{2}.
\end{equation}
Moreover, the continuity of \(|f|\) ensures that \(B_\X(y,L(R)r2^{-k_0})\subseteq\{|f|>t\}\)
for some \(k_0\in\N\), thus
\begin{equation}\label{eq:trace_aux2}
\frac{\mm(\{|f|>t\}\cap B_\X(y,L(R)r2^{-k_0}))}{\mm(B_\X(y,L(R)r2^{-k_0}))}=
\frac{\mm(B_\X(y,L(R)r2^{-k_0}))}{\mm(B_\X(y,L(R)r2^{-k_0}))}=1.
\end{equation}
Combining \eqref{eq:trace_aux1} with \eqref{eq:trace_aux2}, we deduce that there is
a unique integer $k$ with \(0\leq k<k_0\) such that
\begin{equation}\label{eq:trace_aux3}
\frac{\mm(\{|f|>t\}\cap B_\X(y,L(R)r2^{-k}))}{\mm(B_\X(y,L(R)r2^{-k}))}\leq\frac{1}{2}
<\frac{\mm(\{|f|>t\}\cap B_\X(y,L(R)r2^{-(k+1)}))}{\mm(B_\X(y,L(R)r2^{-(k+1)}))}.
\end{equation}
Define \(r_y\coloneqq L(R)r2^{-k}\). The relative isoperimetric inequality and \eqref{eq:trace_aux3} imply that
\[\begin{split}
C_I(R)r_y P_\X(\{|f|>t\},B_\X(y,r_y))&\geq
\min\big\{\mm(B_\X(y,r_y)\cap\{|f|>t\}),\mm(B_\X(y,r_y)\setminus\{|f|>t\})\big\}\\
&=\mm(B_\X(y,r_y)\cap\{|f|>t\})\geq\mm(B_\X(y,r_y/2)\cap\{|f|>t\})\\
&>\frac{\mm(B_\X(y,r_y/2))}{2}\geq\frac{r_y^n}{2^{n+1}a(2R)}.
\end{split}\]
Rearranging the terms, we obtain that
\begin{equation}\label{eq:trace_aux4}
r_y^{n-1}\leq 2^{n+1}a(2R)C_I(2R)P_\X(\{|f|>t\},B_\X(y,r_y)).
\end{equation}
By applying the 5-ball covering lemma to the balls \(B_\X(y,r_y)\), we obtain
a sequence \(\{y_i:i\in\N\}\) in \(\{|f|>t\}\cap B_\X(x,r)\cap\partial\X\) such
that the balls \(\{B_\X(y_i,r_{y_i}):i\in\N\}\) are pairwise disjoint and
\begin{equation}\label{eq:trace_aux5}
\{|f|>t\}\cap B_\X(x,r)\cap\partial\X\subseteq\bigcup_{i\in\N}B_\X(y_i,5r_{y_i}).
\end{equation}
Since \(y_i\in\partial\X\cap B_\X(p,2R)\subseteq\partial\X\cap B_\X(p,5R/2)\) and \(5r_{y_i}<5R\)
for every \(i\in\N\), using the upper density estimate \eqref{eq:upper boundary density estimate} we deduce that
\begin{equation}\label{eq:trace_aux6}\begin{split}
\mathcal H^{n-1}(\{|f|>t\}\cap B_\X(x,r)\cap\partial\X)&\leq
\sum_{i\in\N}\mathcal H^{n-1}(\partial X\cap B_\X(y_i,5r_{y_i}))\\
&\leq A(5R)5^{n-1}\sum_{i\in\N}r_{y_i}^{n-1}\\
&\leq C_T(R)\sum_{i\in\N}P_\X(\{|f|>t\},B_\X(y_i,r_{y_i}))\\
&\leq C_T(R)P_\X(\{|f|>t\})
\end{split}\end{equation}
by \eqref{eq:trace_aux5}, \eqref{eq:trace_aux4} and the fact that \(P_\X(\{|f|>t\},\cdot)\)
is a measure. Integrating \eqref{eq:trace_aux6} in \(t\), we get
\[\begin{split}
\int_{\partial\X\cap B_\X(x,r)}|f|\,\d\mathcal H^{n-1}&=
\int_0^{+\infty}\mathcal H^{n-1}(\{|f|>t\}\cap\partial\X\cap B_\X(x,r))\,\d t\\
&\leq C_T(R)\int_0^{+\infty}P_\X(\{|f|>t\})\,\d t=C_T(R)|D|f||(\X)\\
&\leq C_T(R)\int\lip(|f|)\,\d\mm=C_T(R)\int_{B_\X(x,2r)}\lip(f)\,\d\mm.
\end{split}\]
by the layer cake representation formula and the coarea formula. This proves \eqref{eq:trace_cl}.
\end{proof}
\begin{theorem}\label{thm:dirichlet}
Assume that \(\X\) satisfies the lower boundary density estimate \eqref{eq:boundary-lower} for some \(c_B\).
Then \(\X\) supports the semilocal boundary Dirichlet \(1\)-Poincar\'{e} inequality \eqref{eq:def_BDP}
with \(\lambda=2\) and for some function \(C_{BDP}=C_{BDP}[a,A,C_P,C_I,C_T,r_0,c_B,p]\).
\end{theorem}
\begin{proof}
For every \(R>0\), we define
\[\begin{split}
\tilde C_{BDP}(R)&\coloneqq 2C_P(2R)+\frac{C_T(R)(1+4C_P(2R))a(R)}{c_B(R)},\\
C_{BDP}(R)&\coloneqq C_P(R)+\frac{a(R)^2(2R)^n}{r_0(R)^n}(C_P(R)+\tilde C_{BDP}(R)).
\end{split}\]
Fix any \(x\in\partial\X\cap B_\X(p,R)\) and \(f\in\LIP_c(\X^\circ)\). We claim that
\begin{equation}\label{eq:dirichlet_cl1}
\int_{B_\X(x,r)}|f|\,\d\mm\leq\tilde C_{BDP}(R)r\int_{B_\X(x,2r)}\lip(f)\,\d\mm\quad\text{ for every }r\in(0,r_0(R)),
\end{equation}
where the function \(r_0\colon(0,+\infty)\to(0,+\infty)\) is given by Lemma \ref{lem:trace}. First, observe that
\begin{equation}\label{eq:dirichlet_aux1}
\int_{B_\X(x,r)}|f|\,\d\mm\leq\int_{B_\X(x,2r)}|f-[f]_{B_\X(x,2r)}|\,\d\mm+\mm(B_\X(x, r))|[f]_{B_\X(x,2r)}|.
\end{equation}
Choose \(\eta\in\LIP_c(B_\X(x,2r))\) with \(0\leq\eta\leq 1\), \(\eta=1\) on \(B_\X(x,r)\), and \(\lip_\X\eta\leq 2/r\). Define
\[
g\coloneqq\eta|f-[f]_{B_\X(x,2r)}|\in\LIP_c(B_\X(x,2r)).
\]
Since \(f=0\) on \(\partial\X\), we have that \(g=|[f]_{B_\X(x,2r)}|\) on \(\partial\X\cap B_\X(x,r)\). Note that
\[
\lip(g)\leq\eta\,\lip(f-[f]_{B_\X(x,2r)})+|f-[f]_{B_\X(x,2r)}|\lip(\eta)\leq\lip(f)+\frac{2}{r}|f-[f]_{B_\X(x,2r)}|.
\]
Applying also Lemma \ref{lem:trace} and the \(1\)-Poincar\'{e} inequality, we thus obtain that
\begin{equation}\label{eq:dirichlet_aux2}\begin{split}
&|[f]_{B_\X(x,2r)}|\mathcal H^{n-1}(\partial \X\cap B_\X(x,r))=
\int_{\partial\X\cap B_\X(x,r)}g\,\d\mathcal H^{n-1}\leq C_T(R)\int_{B_\X(x,2r)}\lip(g)\,\d\mm\\
\leq\,&C_T(R)\bigg(\int_{B_\X(x,2r)}\lip(f)\,\d\mm+\frac{2}{r}\int_{B_\X(x,2r)}|f-[f]_{B_\X(x,2r)}|\,\d\mm\bigg)\\
\leq\,&C_T(R)(1+4C_P(2R))\int_{B_\X(x,2r)}\lip(f)\,\d\mm.
\end{split}\end{equation}
Moreover, thanks to the Ahlfors regularity of \((\X,\sfd,\mm)\) and to \eqref{eq:boundary-lower}, we obtain that
\begin{equation}\label{eq:dirichlet_aux3}
\frac{\mm(B_\X(x,r))}{\mathcal H^{n-1}(\partial\X\cap B_\X(x,r))}\leq\frac{a(R)}{c_B(R)}r.
\end{equation}
Applying the \(1\)-Poincar\'{e} inequality to the first term of \eqref{eq:dirichlet_aux1}, and \eqref{eq:dirichlet_aux2}
and \eqref{eq:dirichlet_aux3} to the second one, we conclude that \eqref{eq:dirichlet_cl1} holds. Now, we claim that
\begin{equation}\label{eq:dirichlet_cl2}
\int_{B_\X(x,r)}|f|\,\d\mm\leq C_{BDP}(R)r\int_{B_\X(x,2r)}\lip(f)\,\d\mm\quad\text{ for every }r\in(0,R),
\end{equation}
which yields the statement. The case \(r<r_0(R)\) directly follows from \eqref{eq:dirichlet_cl1} by simply taking into
account that \(\tilde C_{BDP}\leq C_{BDP}\), thus it remains to check the case \(r_0(R)\leq r<R\). Note that
\begin{equation}\label{eq:dirichlet_aux4}
\int_{B_\X(x,r)}|f|\,\d\mm\leq\int_{B_\X(x,r)}|f-[f]_{B_\X(x,r)}|\,\d\mm+\mm(B_\X(x,r))|[f]_{B_\X(x,r)}|.
\end{equation}
By virtue of \eqref{eq:dirichlet_cl1} and of the \(1\)-Poincar\'{e} inequality, we can estimate
\[\begin{split}
|[f]_{B_\X(x,r)}|&\leq|[f]_{B_\X(x,r)}-[f]_{B_\X(x,r_0(R)/2)}|+|[f]_{B_\X(x,r_0(R)/2)}|\\
&\leq\frac{1}{\mm(B_\X(x,r_0(R)/2))}\bigg(\int_{B_\X(x,r)}|f-[f]_{B_\X(x,r)}|\,\d\mm+\int_{B_\X(x,r_0(R)/2)}|f|\,\d\mm\bigg)\\
&\leq\frac{1}{\mm(B_\X(x,r_0(R)/2))}\bigg(C_P(R)r+\tilde C_{BDP}(R)\frac{r_0(R)}{2}\bigg)\int_{B_\X(x,2r)}\lip(f)\,\d\mm,
\end{split}\]
whence (by the Ahlfors regularity of \(\mm\)) it follows that
\begin{equation}\label{eq:dirichlet_aux5}\begin{split}
\mm(B_\X(x,r))|[f]_{B_\X(x,r)}|&\leq\frac{\mm(B_\X(x,R))}{\mm(B_\X(x,r_0(R)/2))}(C_P(R)+\tilde C_{BDP}(R))r\int_{B_\X(x,2r)}\lip(f)\,\d\mm\\
&\leq\frac{a(R)^2(2R)^n}{r_0(R)^n}(C_P(R)+\tilde C_{BDP}(R))r\int_{B_\X(x,2r)}\lip(f)\,\d\mm.
\end{split}\end{equation}
Plugging \eqref{eq:dirichlet_aux5} into \eqref{eq:dirichlet_aux4}, and using again the \(1\)-Poincar\'{e} inequality,
we finally conclude that
\[\begin{split}
\int_{B_\X(x,r)}|f|\,\d\mm&\leq C_P(R)r\int_{B_\X(x,r)}\lip(f)\,\d\mm+\mm(B_\X(x,r))|[f]_{B_\X(x,r)}|\\
&\leq C_{BDP}(R)r\int_{B_\X(x,2r)}\lip(f)\,\d\mm,
\end{split}\]
proving \eqref{eq:dirichlet_cl2} and accordingly the statement.
\end{proof}
\begin{theorem}\label{thm:BDP_to_PI}
Assume that \(\X\) supports the semilocal boundary Dirichlet \(1\)-Poincar\'{e} inequality \eqref{eq:def_BDP} for some
\(\lambda\) and \(C_{BDP}\). Then \(\hat\X\) supports the semilocal \(1\)-Poincar\'{e} inequality with \(\hat\lambda=3\lambda\)
and for some \(\hat C_P=\hat C_P[C_P,C_{BDP},p]\).
\end{theorem}
\begin{proof}
Fix \(p\in\hat\X\). Define \(\hat C_P(R)\coloneqq\max\{C_P(R)+C_{BDP}(R),4(C_P(2R)+C_{BDP}(2R))\}\) for every \(R>0\).
We claim that, given any \(0<r<R\) and \(x\in B_{\hat\X}(p,R)\), it holds that
\begin{equation}\label{eq:BDP_to_PI_cl}
\int_{B_{\hat\X}(x,r)}|f-[f]_{B_{\hat\X}(x,r)}|\,\d\hat\mm\leq\hat C_P(R)r\int_{B_{\hat\X}(x,3\lambda r)}\lip(f)\,\d\hat\mm
\quad\text{ for every }f\in\LIP_c(\hat\X),
\end{equation}
whence the \(1\)-Poincar\'{e} inequality for every \(f\in\LIP(\hat\X)\) follows by an approximation argument.
We split the proof into three cases.
\smallskip

\textbf{Case 1: \(\boldsymbol{x\in\partial\X}\).}
Define \(f_\X\coloneqq f|_\X\) and \(f_{\tilde\X}\coloneqq f|_{\tilde\X}\). Remark \ref{rmk:balls_centered_at_bdry} ensures that
\begin{equation}\label{eq:BDP_to_PI_aux1}
[f]_{B_{\hat\X}(x,r)}=\frac{\int_{B_\X(x,r)}f_\X\,\d\mm+\int_{B_{\tilde\X}(x,r)}f_{\tilde\X}\,\d\tilde\mm}{\mm(B_{\hat\X}(x,r))}
=\frac{[f_\X]_{B_\X(x,r)}+[f_{\tilde\X}]_{B_{\tilde\X}(x,r)}}{2}.
\end{equation}
Denote \(m_\X\coloneqq[f_X]_{B_\X(x,r)}\) and \(m_{\tilde\X}\coloneqq[f_{\tilde\X}]_{B_{\tilde\X}(x,r)}\).
Since \(|f_\X-\frac{m_\X+m_{\tilde\X}}{2}|\leq|f_\X-m_\X|+\frac{1}{2}|m_\X-m_{\tilde\X}|\) and
\(|f_{\tilde\X}-\frac{m_\X+m_{\tilde\X}}{2}|\leq|f_{\tilde\X}-m_{\tilde\X}|+\frac{1}{2}|m_\X-m_{\tilde\X}|\),
it follows from \eqref{eq:BDP_to_PI_aux1} that
\begin{equation}\label{eq:BDP_to_PI_aux1bis}\begin{split}
&\int_{B_{\hat\X}(x,r)}|f-[f]_{B_{\hat\X}(x,r)}|\,\d\hat\mm\\
=\,&\int_{B_\X(x,r)}|f_\X-[f]_{B_{\hat\X}(x,r)}|\,\d\mm+\int_{B_{\tilde\X}(x,r)}|f_{\tilde\X}-[f]_{B_{\hat\X}(x,r)}|\,\d\tilde\mm\\
\leq\,&\int_{B_\X(x,r)}|f_\X-m_\X|\,\d\mm+\int_{B_{\tilde\X}(x,r)}|f_{\tilde\X}-m_{\tilde\X}|\,\d\tilde\mm+\mm(B_\X(x,r))|m_\X-m_{\tilde\X}|.
\end{split}\end{equation}
Let \(i\colon\X\to\tilde\X\) be the canonical identification map. Define \(g\coloneqq f_\X-f_{\tilde\X}\circ i\). Note that \(g\in\LIP(\X)\)
is compactly supported and \(g=0\) on \(\partial\X\). Given that \(m_{\tilde\X}=[f_{\tilde\X}\circ i]_{B_\X(x,r)}\), we obtain that
\[
\mm(B_\X(x,r))|m_\X-m_{\tilde\X}|=\bigg|\int_{B_\X(x,r)}f_\X-f_{\tilde\X}\circ i\,\d\mm\bigg|
\leq\int_{B_\X(x,r)}|g|\,\d\mm.
\]
Consider \(g_\varepsilon\coloneqq\max\{|g|-\varepsilon,0\}\in\LIP_c(\X^\circ)\) for every \(\varepsilon>0\).
Note that \(\lip(g_\varepsilon)\leq\lip(|g|-\varepsilon)=\lip(g)\). By applying the boundary Dirichlet \(1\)-Poincar\'{e} inequality
to \(g_\varepsilon\), we thus obtain that
\begin{equation}\label{eq:BDP_to_PI_aux2}
\int_{B_\X(x,r)}g_\varepsilon\,\d\mm\leq C_{BDP}(R)r\int_{B_\X(x,\lambda r)}\lip(g_\varepsilon)\,\d\mm
\leq C_{BDP}(R)r\int_{B_\X(x,\lambda r)}\lip(g)\,\d\mm.
\end{equation}
By letting \(\varepsilon\searrow 0\) in \eqref{eq:BDP_to_PI_aux2}, we deduce that
\begin{equation}\label{eq:BDP_to_PI_aux3}
\int_{B_\X(x,r)}|g|\,\d\mm\leq C_{BDP}(R)r\int_{B_\X(x,\lambda r)}\lip(g)\,\d\mm.
\end{equation}
Now, note that \(\lip(f_\X)=\lip(f)\) in \(\X^\circ\) and \(\lip(f_{\tilde\X})=\lip(f)\) in \(\tilde\X^\circ\). Moreover, we have that
\begin{equation}\label{eq:BDP_to_PI_aux4}
\lip(g)\leq\lip(f_\X)+\lip(f_{\tilde\X}\circ i)\leq\lip(f_\X)+\lip(f_{\tilde\X})\circ i.
\end{equation}
Since \(\X\) and \(\tilde\X\) are \(1\)-PI spaces, it then follows from \eqref{eq:BDP_to_PI_aux1bis}, \eqref{eq:BDP_to_PI_aux3}
and \eqref{eq:BDP_to_PI_aux4} that
\[\begin{split}
&\int_{B_{\hat\X}(x,r)}|f-[f]_{B_{\hat\X}(x,r)}|\,\d\hat\mm\\
\leq\,&\int_{B_\X(x,r)}|f_\X-m_\X|\,\d\mm+\int_{B_{\tilde\X}(x,r)}|f_{\tilde\X}-m_{\tilde\X}|\,\d\tilde\mm+\mm(B_\X(x,r))|m_\X-m_{\tilde\X}|\\
\leq\,&C_P(R)r\bigg(\int_{B_\X(x,r)}\lip(f_\X)\,\d\mm+\int_{B_{\tilde\X}(x,r)}\lip(f_{\tilde\X})\,\d\tilde\mm\bigg)
+C_{BDP}(R)r\int_{B_\X(x,\lambda r)}\lip(g)\,\d\mm\\
\leq\,&(C_P(R)+C_{BDP}(R))r\bigg(\int_{B_\X(x,\lambda r)}\lip(f_\X)\,\d\mm+\int_{B_{\tilde\X}(x,\lambda r)}\lip(f_{\tilde\X})\,\d\tilde\mm\bigg)\\
=\,&(C_P(R)+C_{BDP}(R))r\int_{B_{\hat\X}(x,\lambda r)}\lip(f)\,\d\hat\mm.
\end{split}\]
This implies that \eqref{eq:BDP_to_PI_cl} is satisfied in the case where \(x\in\partial\X\).
\smallskip

\textbf{Case 2: \(\boldsymbol{0<\hat\sfd(x,\partial\X)<r}\).}
This means that \(B_{\hat\X}(x,r)\cap\partial\X\neq\varnothing\). Choose \(y\in B_{\hat\X}(x,r)\cap\partial\X\).
Since \(B_{\hat\X}(x,r)\subseteq B_{\hat\X}(y,2r)\) and \(y\in B_{\hat\X}(p,2R)\), by accounting for Case 1 we obtain that
\[\begin{split}
|[f]_{B_{\hat\X}(x,r)}-[f]_{B_{\hat\X}(y,2r)}|&\leq
\frac{1}{\hat\mm(B_{\hat\X}(x,r))}\int_{B_{\hat\X}(y,2r)}|f-[f]_{B_{\hat\X}(y,2r)}|\,\d\hat\mm\\
&\leq\frac{2(C_P(2R)+C_{BDP}(2R))}{\hat\mm(B_{\hat\X}(x,r))}r\int_{B_{\hat\X}(y,2\lambda r)}\lip(f)\,\d\hat\mm,
\end{split}\]
whence (by accounting for Case 1 again) it follows that
\[\begin{split}
\int_{B_{\hat\X}(x,r)}|f-[f]_{B_{\hat\X}(x,r)}|\,\d\hat\mm&\leq
\int_{B_{\hat\X}(y,2r)}|f-[f]_{B_{\hat\X}(y,2r)}|\,\d\hat\mm+\hat\mm(B_{\hat\X}(x,r))|[f]_{B_{\hat\X}(x,r)}-[f]_{B_{\hat\X}(y,2r)}|\\
&\leq \hat C_P(R)r\int_{B_{\hat\X}(y,2\lambda r)}\lip(f)\,\d\hat\mm\leq 4\hat C_P(R)r\int_{B_{\hat\X}(x,3\lambda r)}\lip(f)\,\d\hat\mm.
\end{split}\]
This proves \eqref{eq:BDP_to_PI_cl} in the case where \(0<\sfd(x,\partial\X)<r\).
\smallskip

\textbf{Case 3: \(\boldsymbol{\hat\sfd(x,\partial\X)\geq r}\).} If \(x\in\X^\circ\), then \(B_{\hat\X}(x,r)=B_\X(x,r)\), thus accordingly the
\(1\)-Poincar\'{e} inequality on \(\X\) implies that
\[\begin{split}
\int_{B_{\hat\X}(x,r)}|f-[f]_{B_{\hat\X}(x,r)}|\,\d\hat\mm&=\int_{B_\X(x,r)}|f-[f]_{B_\X(x,r)}|\,\d\mm
\leq C_P(R)r\int_{B_\X(x,r)}\lip(f)\,\d\mm\\
&\leq\hat C_P(R)r\int_{B_{\hat\X}(x,3\lambda r)}\lip(f)\,\d\hat\mm,
\end{split}\]
proving \eqref{eq:BDP_to_PI_cl} in the case where \(x\in\X^\circ\) and \(\hat\sfd(x,\partial\X)\geq r\).
The other case, namely, \(x\in\tilde\X^\circ\) and \(\hat\sfd(x,\partial\X)\geq r\), can be treated in a similar way.
All in all, the statement is established.
\end{proof}

\begin{remark}{\rm
It follows from \cite[Theorem 2]{KoLT2010} that the semilocal boundary Dirichlet \(1\)-Poincar\'e inequality \eqref{eq:def_BDP}
is also equivalent to the \emph{boundary capacity condition}
\[
\mathrm{cap}_1 (B_\X (x,r)\cap \partial\X, B_\X(x,2r))\geq c(R)r^{n-1}
\]
for every \(0<r<R\) and \(x\in\partial\X\cap B_\X(p,R)\), where \({\rm cap}_1\) denotes the variational \(1\)-capacity.
\fr}\end{remark}
\section{Distance function to the boundary: Laplacian estimates and transport rays}
Throughout this section, we assume that \((\X,\sfd,\mm)\) is a \({\sf ncRCD}(K,n)\) space, for some \(K\in\N\) and \(n\in\N\)
with \(n\geq 2\). The needle decomposition of \(\mm\) induced by \(\sfd_{\partial\X}\) will be denoted by
\[
\mm=\int_Q(\gamma_\alpha^{\partial\X})_\#(h_\alpha^{\partial\X}\mathscr L^1|_{I_\alpha^{\partial\X}})\,\d\mathfrak q(\alpha).
\]
By Theorem \ref{eq:values_needles_bdry}, we can assume without loss of generality that \(h_\alpha^{\partial\X}\colon I_\alpha^{\partial\X}\to[0,+\infty)\)
is a continuous \({\sf CD}(K,n)\) density of \(\mathfrak q\)-a.e.\ \(\alpha\in Q\). We also assume that \eqref{eq:values_needles_bdry} holds.
\medskip

For any \(\kappa\in\R\), we denote by \(\tan_\kappa\) the generalised tangent function of coefficient \(\kappa\). Namely,
letting \(D_\kappa\coloneqq+\infty\) if \(\kappa\leq 0\) and \(D_\kappa\coloneqq\frac{\pi}{2\sqrt\kappa}\) if \(\kappa>0\)
we define \(\tan_\kappa\colon(-D_\kappa,D_\kappa)\to\R\) as
\begin{equation}\label{eq:def_gener_tan_fc}
\tan_\kappa(t)\coloneqq\left\{\begin{array}{lll}
\sqrt\kappa\tan(\sqrt\kappa t)\\
0\\
-\sqrt{\-\kappa}\tanh(\sqrt{-\kappa}t)
\end{array}\quad\begin{array}{lll}
\text{ if }\kappa>0,\\
\text{ if }\kappa=0,\\
\text{ if }\kappa<0.
\end{array}\right.
\end{equation}
\begin{lemma}\label{lem:equiv_symm_needle_CD-density}
Let \(I\subseteq\R\) be a closed interval with \(\max(I)=0\). Let \(h\colon I\to[0,+\infty)\) be a given function.
We denote by \(\hat I\) the closed interval \(I\cup(-I)\subseteq\R\), and we define \(\hat h\colon\hat I\to[0,+\infty)\) as
\begin{equation}\label{eq:def_even_reflection}
\hat h(t)\coloneqq h(-|t|)\quad\text{ for every }t\in\hat I.
\end{equation}
We say that \(\hat h\) is the \emph{even reflection} of \(h\). Assume that \(h\) is a continuous \({\sf CD}(K,N)\)
density, for some \(K\in\R\) and \(N\in(1,\infty]\). Then the following conditions are equivalent:
\begin{itemize}
\item[\(\rm i)\)] \(\hat h\) is a \({\sf CD}(K,N)\) density.
\item[\(\rm ii)\)] $|I|\le D_{\frac{K}{N-1}} $ and
\begin{equation}\label{eq:equiv_symm_needle_cl}
\frac{\d}{\d t}h^{\frac{1}{N-1}}(t)\geq-\tan_{\frac{K}{N-1}}(t)h^{\frac{1}{N-1}}(t)\quad\text{ for }\mathscr L^1\text{-a.e.\ }t\in I,
\end{equation}
to be interpreted as \(\frac{\d}{\d t}\log h(t)\geq-Kt\) for \(\mathscr L^1\)-a.e.\ \(t\in I\) in the case where \(N=\infty\).
\item[\(\rm iii)\)] \(h(0)>0\) and \(h'_-(0)\geq 0\), where \(h'_-(0)\) denotes the left derivative of \(h\) at \(0\).
\end{itemize}
\end{lemma}
\begin{proof}
Note that if \(\hat h\) is a \({\sf CD}(K,N)\) density, then \(h(0)=\hat h(0)>0\). Moreover, if condition ii) holds,
then integrating the corresponding differential inequality yields, for every \(t_0\in I\),
\[\begin{split}
h(0)\geq h(t_0)\exp\bigg(-(N-1)\int_{t_0}^0\tan_{\frac{K}{N-1}}(s)\,\d s\bigg)&\quad\text{ if }N<\infty,\\
\log h(0)\geq\log h(t_0)+\frac{K}{2}t_0^2&\quad\text{ if }N=\infty.
\end{split}\]
In either case, we deduce that \(h(0)>0\). Therefore, in proving the equivalence of i), ii), and iii),
we may make the further a priori assumption that \(h(0)>0\).

Now, assume that \(N<\infty\). Define \(g\coloneqq h^{\frac{1}{N-1}}\), \(\hat g\coloneqq\hat h^{\frac{1}{N-1}}\)
and \(\tilde g\coloneqq\hat g|_{-I}\). Note that \(\tilde g(t)=g(-t)\) for every \(t\in -I\). Since the function \(\hat g\)
is continuous and \(\tilde g'_+(0)=-g'_-(0)\), where \(\tilde g'_+(0)\) denotes the right derivative of \(\tilde g\) at \(0\),
the BV integration-by-parts formula ensures that
\[
D^2\hat g=D^2 g|_{{\rm int}I}+D^2\tilde g|_{{\rm int}(-I)}-2 g'_-(0)\delta_0
\]
in the sense of distributions in the interior of \(\hat I\). Adding \(\frac{K}{N-1}\hat g\mathscr L^1|_{{\rm int}\hat I}\) to both sides,
we obtain
\[
D^2\hat g+\frac{K}{N-1}\hat g\mathscr L^1=\bigg(D^2 g+\frac{K}{N-1}g\mathscr L^1\bigg)\bigg|_{{\rm int}I}
+\bigg(D^2\tilde g+\frac{K}{N-1}\tilde g\mathscr L^1\bigg)\bigg|_{{\rm int}(-I)}-2 g'_-(0)\delta_0.
\]
Taking \eqref{eq:distrib_equiv_CD-density} into account, we infer that
\[
\hat h\text{ is a }{\sf CD}(K,N)\text{ density}\quad\Longleftrightarrow\quad g'_-(0)\geq 0.
\]
Furthermore, a Riccati comparison argument (see e.g.\ \cite[Lemma 4.10]{BurtscherKettererMcCannWoolgar2020}) gives that
\[
g'_-(0)\geq 0\quad\Longleftrightarrow\quad g'(t)\geq-\tan_{\frac{K}{N-1}}(t)g(t)\;\text{ for }\mathscr L^1\text{-a.e.\ }t\in I.
\]
Note also that \(g'_-(0)=\frac{1}{N-1}h(0)^{\frac{2-N}{N-1}}h'_-(0)\), so that \(g'_-(0)\geq 0\) if and only if \(h'_-(0)\geq 0\).
This yields the sought conclusion in the case where \(N<\infty\). The case \(N=\infty\) can be established in a similar way:
letting \(\tilde h\coloneqq\hat h|_{-I}\), we have that
\[
D^2\log\hat h=D^2\log h|_{{\rm int}I}+D^2\log \tilde h|_{{\rm int}(-I)}-2(\log h)'_-(0)\delta_0\quad\text{ as distributions in }{\rm int}(\hat I).
\]
It follows that \(\hat h\) is a \({\sf CD}(K,\infty)\) density if and only if \((\log h)'_-(0)\geq 0\), which is in turn equivalent
to requiring that \(\frac{\d}{\d t}\log h(t)\geq-Kt\) for \(\mathscr L^1\)-a.e.\ \(t\in I\).
Since \((\log h)'_-(0)=h'_-(0)/h(0)\), we also have that \((\log h)'_-(0)\geq 0\) if and only if \(h'_-(0)\geq 0\).
This completes the proof.
\end{proof}
\begin{corollary}\label{cor:self-improv_needles}
Let \(I\subseteq\R\) be a closed interval with \(\max(I)=0\), and \(h\colon I\to[0,+\infty)\) a continuous \({\sf CD}(K,N)\)
density for some \(K\in\R\) and \(N\in(1,\infty]\). Then, for every \(N'\in(N,\infty]\), it holds that
\[
\hat h\text{ is a }{\sf CD}(K,N)\text{ density}\quad\Longleftrightarrow\quad\hat h\text{ is a }{\sf CD}(K,N')\text{ density.}
\]
\end{corollary}
\begin{proof}
Note that \(h\) is in particular a \({\sf CD}(K,N')\) density. The statement thus follows from Lemma \ref{lem:equiv_symm_needle_CD-density},
since condition iii) therein is independent of \(N\).
\end{proof}
\begin{theorem}\label{thm:equiv_sharp_Lapl_bound}
Let \(N\in[n,\infty]\) be given. Then the following conditions are equivalent:
\begin{itemize}
\item[\(\rm i)\)] $|I_\alpha^{\partial\X}|\le D_{K,N-1}/2$ and \(\frac{\d}{\d t}\log h_\alpha^{\partial\X}(t)\geq-(N-1)\tan_{\frac{K}{N-1}}(t)\) for \(\mathscr L^1\)-a.e.\ \(t\in I_\alpha^{\partial\X}\), for
\(\mathfrak q\)-a.e.\ \(\alpha\in Q\).
\item[\(\rm ii)\)]$\sfd_{\partial\X}<D_{K,N-1}/2$  $\mm$-a.e.\ in \(\X^\circ\)  and  \(\Delta^{\rm ac}\sfd_{\partial\X}\leq-(N-1)\tan_{\frac{K}{N-1}}\circ\sfd_{\partial\X}\) in \(\X^\circ\).
\item[\(\rm iii)\)] \(\hat h_\alpha^{\partial\X}\colon\hat I_\alpha^{\partial\X}\to[0,+\infty)\) is a \({\sf CD}(K,N)\) density
for \(\mathfrak q\)-a.e.\ \(\alpha\in Q\).
\end{itemize}
In the case \(N=\infty\), item i) becomes \(\frac{\d}{\d t}\log h_\alpha^{\partial\X}(t)\geq-Kt\),
while ii) becomes \(\Delta^{\rm ac}\sfd_{\partial\X}\leq-K\sfd_{\partial\X}\).
\end{theorem}
\begin{proof}
We know from \cite[Corollary 4.16(2)]{Ca:Mo:20} that
\[
\Delta^{\rm ac}\sfd_{\partial\X}|_{\X^\circ}=-(\log h_\alpha^{\partial\X})'\mm.
\]
Assume that \(N<\infty\). Imposing \(\Delta^{\rm ac}\sfd_{\partial\X}\leq-(N-1)\tan_{\frac{K}{N-1}}\circ\sfd_{\partial\X}\) in \(\X^\circ\)
is thus equivalent to
\[
-(\log h_\alpha^{\partial\X})'(t)\leq-(N-1)\tan_{\frac{K}{N-1}}(\sfd_{\partial\X}(\gamma_\alpha^{\partial\X}(t)))=
-(N-1)\tan_{\frac{K}{N-1}}(-t)=(N-1)\tan_{\frac{K}{N-1}}(t)
\]
for \(\mathfrak q\)-a.e.\ \(\alpha\in Q\) and \(\mathscr L^1\)-a.e.\ \(t\in I_\alpha^{\partial\X}\). As for the case \(N=\infty\),
we have that \(\Delta^{\rm ac}\sfd_{\partial\X}\leq-K\sfd_{\partial\X}\) in \(\X^\circ\) is equivalent to
\(-(\log h_\alpha^{\partial\X})'(t)\leq-K\sfd_{\partial\X}(\gamma_\alpha^{\partial\X}(t))=Kt\)
for \(\mathfrak q\)-a.e.\ \(\alpha\in Q\) and \(\mathscr L^1\)-a.e.\ \(t\in I_\alpha^{\partial\X}\).
All in all, i) and ii) are equivalent.
Next, let us prove that i) and iii) are equivalent. Assume first that \(N<\infty\). For \(\mathfrak q\)-a.e.\ \(\alpha\in Q\) and
\(\mathscr L^1\)-a.e.\ \(t\in I_\alpha^{\partial\X}\), we have that
\[
\frac{\d}{\d t}(h_\alpha^{\partial\X})^{\frac{1}{N-1}}(t)
=\frac{1}{N-1}(h_\alpha^{\partial\X})^{\frac{1}{N-1}-1}(t)\frac{\d}{\d t}h_\alpha^{\partial\X}(t)
\geq-\tan_{\frac{K}{N-1}}(t)(h_\alpha^{\partial\X})^{\frac{1}{N-1}}(t)
\]
if and only if \(\frac{\d}{\d t}h_\alpha^{\partial\X}(t)\geq-(N-1)\tan_{\frac{K}{N-1}}(t)h_\alpha^{\partial\X}(t)\).
Thanks to Lemma \ref{lem:equiv_symm_needle_CD-density}, we conclude that i) and iii) are equivalent when \(N<\infty\).
The case \(N=\infty\) is a direct consequence of Lemma \ref{lem:equiv_symm_needle_CD-density}.
\end{proof}
\begin{proposition}\label{prop:needles_to_BDP_cl1}
Assume that
\begin{equation}\label{eq:needles_to_BDP_hp}
\frac{\d}{\d t}\log h_\alpha^{\partial\X}(t)\geq-Kt\quad\text{ for }\mathscr L^1\text{-a.e.\ }t\in I_\alpha^{\partial\X},
\text{ for }\mathfrak q\text{-a.e.\ }\alpha\in Q.
\end{equation}
Then the space \(\X\) supports the semilocal boundary Dirichlet \(1\)-Poincar\'{e} inequality \eqref{eq:def_BDP}
with \(\lambda=2\) and \(C_{BDP}(R)=e^{K^-R^2}\).
\end{proposition}
\begin{proof}
Fix \(p\in\X\), \(0<r<R\), \(x\in\partial\X\cap B_\X(p,R)\) and \(f\in\LIP_c(\X^\circ)\). Let us define
\[\begin{split}
Q_{x,r}&\coloneqq\big\{\alpha\in Q\;\big|\;\X_\alpha^{\partial\X}\cap B_\X(x,r)\neq\varnothing\big\},\\
R_{x,r}&\coloneqq\big\{\gamma_\alpha^{\partial\X}(t)\;\big|\;\alpha\in Q_{x,r},\,t\in I_\alpha^{\partial\X}\cap(-r,0)\big\}.
\end{split}\]
Denote \(m_{\alpha,r}\coloneqq\inf(I_\alpha^{\partial\X}\cap(-r,0))\) for brevity. We claim that
\begin{equation}\label{eq:needles_to_BDP_cl1}
B_\X(x,r)\subseteq R_{x,r}\subseteq B_\X(x,2r)\quad\text{ up to }\mm\text{-null sets.}
\end{equation}
To prove the first inclusion, fix \(y\in B_\X(x,r)\cap\mathcal T_{\partial\X}^{nb}\).
Since \(\{\X_\alpha^{\partial\X}:\alpha\in Q\}\) is a partition of \(\mathcal T_{\partial\X}^{nb}\), there exist
\(\alpha\in Q_{x,r}\) and \(t\in I_\alpha^{\partial\X}\) such that \(y=\gamma_\alpha^{\partial\X}(t)\). Then \(-t=\sfd_{\partial\X}(\gamma_\alpha^{\partial\X}(t))\leq\sfd(y,x)<r\).
This means that \(t\in I_\alpha^{\partial\X}\cap(-r,0)\) and thus \(y\in R_{x,r}\). Since \(\mm\)-a.e.\ point of
\(B_\X(x,r)\) belongs to \(B_\X(x,r)\cap\mathcal T_{\partial\X}^{nb}\), we have shown that the first equality
in \eqref{eq:needles_to_BDP_cl1} holds in the \(\mm\)-a.e.\ sense. To prove the second inclusion, fix \(\alpha\in Q_{x,r}\)
and \(t\in I_\alpha^{\partial\X}\cap(-r,0)\). Chosen \(t_0\in I_\alpha^{\partial\X}\) so that \(\gamma_\alpha^{\partial\X}(t_0)\in B_\X(x,r)\),
we can estimate \(\sfd(\gamma_\alpha^{\partial\X}(t),x)\leq\sfd(\gamma_\alpha^{\partial\X}(t),\gamma_\alpha^{\partial\X}(t_0))
+\sfd(\gamma_\alpha^{\partial\X}(t_0),x)<|t-t_0|+r<2r\),
so that \(\gamma_\alpha^{\partial\X}(t)\in B_\X(x,2r)\). This shows that \(R_{x,r}\subseteq B_\X(x,2r)\). All in all, the claim
\eqref{eq:needles_to_BDP_cl1} is proved.

Next, observe that \eqref{eq:needles_to_BDP_hp} can be rewritten as
\[
\frac{\d}{\d t}h_\alpha^{\partial\X}(t)\geq-Kh_\alpha^{\partial\X}(t)t\quad\text{ for }\mathscr L^1\text{-a.e.\ }t\in I_\alpha^{\partial\X},
\text{ for }\mathfrak q\text{-a.e.\ }\alpha\in Q.
\]
Accounting for Gr\"{o}nwall's inequality, it thus follows that for \(\mathfrak q\)-a.e.\ \(\alpha\in Q\) it holds that
\begin{equation}\label{eq:needles_to_BDP_cl2}
h_\alpha^{\partial\X}(s)\geq h_\alpha^{\partial\X}(t)e^{\frac{-K(s^2-t^2)}{2}}\quad\text{ for every }t,s\in I_\alpha^{\partial\X}\text{ with }t<s.
\end{equation}
Taking \eqref{eq:values_needles_bdry} and \eqref{eq:needles_to_BDP_cl2} into account, and using Fubini's theorem,
for \(\mathfrak q\)-a.e.\ \(\alpha\in Q\) we obtain that
\[\begin{split}
\int_{I_\alpha^{\partial\X}\cap(-r,0)}h_\alpha^{\partial\X}(t)\big|f(\gamma_\alpha^{\partial\X}(t))\big|\,\d t
&=\int_{m_{\alpha,r}}^0 h_\alpha^{\partial\X}(t)\big|f(\gamma_\alpha^{\partial\X}(0))-f(\gamma_\alpha^{\partial\X}(t))\big|\,\d t\\
&\leq\int_{m_{\alpha,r}}^0 h_\alpha^{\partial\X}(t)\int_t^0\bigg|\frac{\d}{\d s}f(\gamma_\alpha^{\partial\X}(s))\bigg|\,\d s\,\d t\\
&\leq\int_{m_{\alpha,r}}^0 h_\alpha^{\partial\X}(t)\int_t^0\lip(f)(\gamma_\alpha^{\partial\X}(s))\,\d s\,\d t\\
&=\int_{m_{\alpha,r}}^0\lip(f)(\gamma_\alpha^{\partial\X}(s))\int_{m_{\alpha,r}}^s h_\alpha^{\partial\X}(t)\,\d t\,\d s\\
&\leq\int_{m_{\alpha,r}}^0\lip(f)(\gamma_\alpha^{\partial\X}(s))h_\alpha^{\partial\X}(s)\int_{m_{\alpha,r}}^s e^{-\frac{K(s^2-t^2)}{2}}\,\d t\,\d s\\
&\leq e^{K^-r^2}r\int_{I_\alpha^{\partial\X}}\lip(f)(\gamma_\alpha^{\partial\X}(s))h_\alpha^{\partial\X}(s)\,\d s.
\end{split}\]
By integrating with respect to \(\mathfrak q\) and using \eqref{eq:needles_to_BDP_cl1}, we thus conclude that
\[\begin{split}
\int_{B_\X(x,r)}|f|\,\d\mm&\leq\int_{R_{x,r}}|f|\,\d\mm
=\int_{Q_{x,r}}\int_{I_\alpha^{\partial\X}\cap(-r,0)}h_\alpha^{\partial\X}(t)|f(\gamma_\alpha^{\partial\X}(t))|\,\d t\,\d\mathfrak q(\alpha)\\
&\leq e^{K^-r^2}r\int_{Q_{x,r}}\int_{I_\alpha^{\partial\X}\cap(-r,0)}\lip(f)(\gamma_\alpha^{\partial\X}(s))h_\alpha^{\partial\X}(s)\,\d s\,\d\mathfrak q(\alpha)\\
&=e^{K^-r^2}r\int_{R_{x,r}}\lip(f)\,\d\mm\leq e^{K^-R^2}r\int_{B_\X(x,2r)}\lip(f)\,\d\mm.
\end{split}\]
This completes the proof of the statement.
\end{proof}

We define the \emph{signed distance function to \(\partial\X\)} as
\[
\hat\sfd_{\partial\X}^\sigma(x)\coloneqq\left\{\begin{array}{ll}
\hat\sfd(x,\partial\X)\\
-\hat\sfd(x,\partial\X)
\end{array}\quad\begin{array}{ll}
\text{ for every }x\in\X,\\
\text{ for every }x\in\tilde\X.
\end{array}\right.
\]
The resulting function \(\hat\sfd_{\partial\X}^\sigma\colon\hat\X\to\R\) is \(1\)-Lipschitz
and satisfies \(\hat\sfd_{\partial\X}^\sigma(x)=\sfd(x,\partial\X)=\sfd_{\partial\X}(x)\) for every \(x\in\X\)
and \(\hat\sfd_{\partial\X}^\sigma(x)=-\tilde\sfd(x,\partial\X)\) for every \(x\in\tilde\X\).
Assuming that \((\hat\X,\hat\sfd,\hat\mm)\) is a \({\sf ncRCD}(K,n)\) space, we have
\(\hat\X\setminus\partial\X=\{\hat\sfd_{\partial\X}^\sigma\neq 0\}\subseteq\mathcal T_{\hat\sfd_{\partial\X}^\sigma}\)
by the first paragraph of \cite[Section 4.3]{Ca:Mo:20} and
\(\mathcal T_{\hat\sfd_{\partial\X}^\sigma}=\mathcal T_{\hat\sfd_{\partial\X}^\sigma}^{nb}\) by
\cite[Lemma 3.5]{Ca:Mo:20}. Given that \(\hat\mm(\partial\X)=0\), this implies that
\(\mathcal T_{\hat\sfd_{\partial\X}^\sigma}^{nb}=\hat\X\) up to \(\hat\mm\)-null sets, thus
there is a needle decomposition of \(\hat\mm\) induced by \(\hat\sfd_{\partial\X}^\sigma\).
In the next result, we prove that such needle decomposition is precisely given by
the even reflections of the needles induced by \(\sfd_{\partial\X}\) in \(\X\).
\begin{lemma}\label{lem:needles_double}
Assume that \((\hat\X,\hat\sfd,\hat\mm)\) is a \({\sf ncRCD}(K,n)\) space.
Let \(\hat h_\alpha^{\partial\X}\colon\hat I_\alpha^{\partial\X}\to[0,+\infty)\)
denote the even reflection of \(h_\alpha^{\partial\X}\) for every \(\alpha\in Q\).
Let us define the curve \(\hat\gamma_\alpha^{\partial\X}\colon\hat I_\alpha^{\partial\X}\to\hat\X\) as
\[
\hat\gamma_\alpha^{\partial\X}(t)\coloneqq\left\{\begin{array}{ll}
\gamma_\alpha^{\partial\X}(t)\\
i(\gamma_\alpha^{\partial\X}(-t))
\end{array}\quad\begin{array}{ll}
\text{ for every }t\in I_\alpha^{\partial\X},\\
\text{ for every }t\in-I_\alpha^{\partial\X},
\end{array}\right.
\]
where \(i\colon\X\to\tilde\X\) stands for the canonical identitification map. Then we have that
\[
\hat\mm=\int_Q(\hat\gamma_\alpha^{\partial\X})_\#(\hat h_\alpha^{\partial\X}\mathscr L^1|_{\hat I_\alpha^{\partial\X}})\,\d\mathfrak q(\alpha)
\]
is the needle decomposition of \(\hat\mm\) induced by \(\hat\sfd_{\partial\X}^\sigma\).
\end{lemma}
\begin{proof}
For brevity, we write \({\sf D}\coloneqq\hat\sfd_{\partial\X}^\sigma\), \(\gamma\coloneqq\gamma^{\partial\X}_\alpha\) and
\(\hat\gamma\coloneq\hat\gamma^{\partial\X}_\alpha\). We claim that
\begin{equation}\label{eq:needles_double_aux}
{\sf D}(\hat\gamma(t)-{\sf D}(\hat\gamma(s))=\hat\sfd(\hat\gamma(s),\hat\gamma(t))
\quad\text{ for every }\alpha\in Q\text{ and }t,s\in\hat I_\alpha^{\partial\X}\text{ with }t<s.
\end{equation}
If \(t<s\leq 0\), then one has
\(\hat\sfd(\hat\gamma(s),\hat\gamma(t))=\sfd(\gamma(s),\gamma(t))=\sfd_{\partial\X}(\gamma(s))-\sfd_{\partial\X}(\gamma(t))
={\sf D}(\hat\gamma(t))-{\sf D}(\hat\gamma(s))\). If \(0\leq t<s\), then
\(\hat\sfd(\hat\gamma(s),\hat\gamma(t))=\sfd(\gamma(-t),\gamma(-s))=\sfd_{\partial\X}(\gamma(-t))-\sfd_{\partial\X}(\gamma(-s))
={\sf D}(\hat\gamma(t))-{\sf D}(\hat\gamma(s))\). Finally, let us consider the case where \(t<0<s\). Then we have that
\[\begin{split}
\hat\sfd(\hat\gamma(s),\hat\gamma(t))&\leq\sfd(\gamma(0),\gamma(t))+\tilde\sfd(\hat\gamma(s),\hat\gamma(0))
=\sfd(\gamma(0),\gamma(t))+\sfd(\gamma(-s),\gamma(0))\\
&={\sf D}(\gamma(t))-{\sf D}(\gamma(0))+{\sf D}(\gamma(-s))-{\sf D}(\gamma(0))={\sf D}(\hat\gamma(t))-{\sf D}(\hat\gamma(s)).
\end{split}\]
Since \({\sf D}\) is \(1\)-Lipschitz, it follows that \(\hat\sfd(\hat\gamma(s),\hat\gamma(t))={\sf D}(\hat\gamma(t))-{\sf D}(\hat\gamma(s))\).
All in all, \eqref{eq:needles_double_aux} is proved. In particular, \(\hat\gamma_\alpha^{\partial\X}\colon\hat I_\alpha^{\partial\X}\to\hat\X\)
is an isometry for every \(\alpha\in Q\). Taking into account the fact that \((\hat\X,\hat\sfd)\) is non-branching
(by \cite[Theorem 1.3]{Deng2025}) and the discussion preceding the statement of this lemma, we deduce that
\(\mathcal T_{\partial\X}^{nb}\cup i(\mathcal T_{\partial\X}^{nb})=\hat\X\) up to \(\hat\mm\)-null sets. Moreover, for every
\(\hat\mm\)-measurable function \(f\colon\hat\X\to[0,+\infty)\) we can compute
\[\begin{split}
\int f\,\d\hat\mm&=\int_\X f|_\X\,\d\mm+\int_{\tilde\X}f|_{\tilde\X}\,\d\tilde\mm=\int_\X f(x)+(f\circ i)(x)\,\d\mm\\
&=\int_Q\int_{I_\alpha^{\partial}}h_\alpha^{\partial\X}(t)\big(f(\gamma_\alpha^{\partial\X}(t))+(f\circ i)(\gamma_\alpha^{\partial\X}(t))\big)\,\d t\,\d\mathfrak q(\alpha)\\
&=\int_Q\int_{\hat I_\alpha^{\partial\X}}\hat h_\alpha^{\partial\X}(t)f(\hat\gamma_\alpha^{\partial\X}(t))\,\d t\,\d\mathfrak q(\alpha).
\end{split}\]
This yields the desired conclusion.
\end{proof}

We conclude by establishing the implications between the various conditions considered above.
\begin{theorem}\label{thm:vertical_implications}
The following properties hold:
\begin{itemize}
\item[\(\rm i)\)] If \((\hat\X,\hat\sfd,\hat\mm)\) is a \({\sf ncRCD}(K,n)\) space, then
\(\Delta^{\rm ac}\sfd_{\partial\X}\leq-(n-1)\tan_{\frac{K}{n-1}}\circ\sfd_{\partial\X}\) in \(\X^\circ\).
\item[\(\rm ii)\)] \(\Delta^{\rm ac}\sfd_{\partial\X}\leq-(n-1)\tan_{\frac{K}{n-1}}\circ\sfd_{\partial\X}\)
in \(\X^\circ\) if and only if \(\Delta^{\rm ac}\sfd_{\partial\X}\leq-K\sfd_{\partial\X}\) in \(\X^\circ\).
\item[\(\rm iii)\)] If \(\Delta^{\rm ac}\sfd_{\partial\X}\leq-K\sfd_{\partial\X}\) in \(\X^\circ\), then
\((\hat\X,\hat\sfd,\mm)\) is a \(1\)-PI space.
\end{itemize}
\end{theorem}
\begin{proof}
\ \\
\(\boldsymbol{{\rm i)}.}\) Assume \((\hat\X,\hat\sfd,\hat\mm)\) is a \({\sf ncRCD}(K,n)\) space.
Applying Theorem \ref{thm:1D_char_RCD} and Lemma \ref{lem:needles_double}, we deduce that
\(\hat h_\alpha^{\partial\X}\colon\hat I_\alpha^{\partial\X}\to[0,+\infty)\) is a \({\sf CD}(K,N)\) density
for \(\mathfrak q\)-a.e.\ \(\alpha\in Q\), thus ii) holds by Theorem \ref{thm:equiv_sharp_Lapl_bound}.
\smallskip

\noindent\(\boldsymbol{{\rm ii)}.}\) It follows from Theorem \ref{thm:equiv_sharp_Lapl_bound} and Corollary \ref{cor:self-improv_needles}.
\smallskip

\noindent\(\boldsymbol{{\rm iii)}.}\) It follows from Theorem \ref{thm:equiv_sharp_Lapl_bound}, Proposition
\ref{prop:needles_to_BDP_cl1} and Theorem \ref{thm:BDP_to_PI}.
\end{proof}
%
%
%
%
%
%

%
%
%
%
\end{document}